\documentclass[a4paper,11pt,reqno]{amsart}
\usepackage[T1]{fontenc}
\usepackage{lmodern,mathtools,amssymb}
\usepackage[expansion=false]{microtype}
\usepackage[a4paper,textwidth=158mm,textheight=233mm,headsep=15pt,headheight=14pt,centering]{geometry}
\usepackage[hidelinks,bookmarksnumbered,bookmarksdepth=2]{hyperref}
\hypersetup{pdftitle={Sharp regularity thresholds for determining the winding number from Fourier moduli},
  pdfauthor={Hongzhe Tao and Wenming Zou},
  pdfsubject={Circle-valued maps and Open Problem 5.5 of H. Brezis},
  pdfkeywords={Fourier coefficients, degree, circle maps, autocorrelation, fractional Sobolev spaces}}
\allowdisplaybreaks[2]
\numberwithin{equation}{section}
\newtheorem{theorem}{Theorem}[section]
\newtheorem{prop}[theorem]{Proposition}
\newtheorem{lemma}[theorem]{Lemma}
\newtheorem{cor}[theorem]{Corollary}

\newcommand{\T}{\mathbb T}
\newcommand{\R}{\mathbb R}
\newcommand{\Z}{\mathbb Z}
\newcommand{\C}{\mathbb C}
\newcommand{\Sph}{\mathbb S^1}
\newcommand{\wh}{\widehat}
\newcommand{\ep}{\varepsilon}
\newcommand{\vv}{\varphi}
\newcommand{\ii}{\mathrm i}
\newcommand{\dd}{\,\mathrm d}
\newcommand{\one}{\mathbf{1}}
\newcommand{\supp}{\operatorname{supp}}
\newcommand{\real}{\operatorname{Re}}
\newcommand{\imag}{\operatorname{Im}}
\newcommand{\sgn}{\operatorname{sgn}}
\newcommand{\av}[1]{\left\langle #1\right\rangle_{\T}}
\newcommand{\un}[1]{\lVert #1\rVert_\infty}
\newcommand{\A}{\mathcal A}
\newcommand{\B}{\mathcal B}
\newcommand{\D}{\mathcal D}
\newcommand{\F}{\mathcal F}
\newcommand{\G}{\mathcal G}
\newcommand{\K}{\mathcal K}
\newcommand{\N}{\mathcal N}
\newcommand{\Q}{\mathcal Q}
\newcommand{\Sch}{\mathcal S}
\newcommand{\aaa}{\mathfrak a}
\newcommand{\doi}[1]{\href{https://doi.org/#1}{\nolinkurl{doi:#1}}}
\newcommand{\arxiv}[1]{\href{https://arxiv.org/abs/#1}{\nolinkurl{arXiv:#1}}}
\title[The winding number and Fourier moduli]{Sharp regularity thresholds for determining\\ the winding number from Fourier moduli}
\author{Hongzhe Tao}
\author{Wenming Zou}
\address{Department of Mathematical Sciences, Tsinghua University,\newline
No.~1 Tsinghua Garden, Beijing 100084, People's Republic of China}
\email[Hongzhe Tao]{\href{mailto:taohz25@mails.tsinghua.edu.cn}{taohz25@mails.tsinghua.edu.cn}}
\email[Wenming Zou]{\href{mailto:zou-wm@mail.tsinghua.edu.cn}{zou-wm@mail.tsinghua.edu.cn}}
\date{December 14, 2026}

\begin{document}

\begin{abstract}
We determine when equality of the indexed Fourier moduli of two circle-valued maps forces equality of their winding numbers. For H\"older exponents $0<\beta\le\alpha\le1$, equal Fourier moduli imply equal winding numbers for every pair precisely when
\begin{equation*}
                         2\alpha+\beta>1 .
\end{equation*}
At each point of the critical line $2\alpha+\beta=1$, we construct $f\in C^{0,\alpha}$ and $g\in C^{0,\beta}$ with
\begin{equation*}
 |\wh f(n)|=|\wh g(n)|\quad(n\in\Z),\qquad \deg f=1,\quad\deg g=0 .
\end{equation*}
The same example has $\wh f(n)=\wh g(n)$ for $n\notin6\Z$ and $g\in W^{1/q,q}$ for every finite $q>3$. For the critical Sobolev classes $W^{1/p,p}$ and $W^{1/q,q}$, $1<p\le q<\infty$, the necessary and sufficient condition is
\begin{equation*}
                         p\le2\qquad\text{or}\qquad q\le3 .
\end{equation*}
For a pair in $C^{0,a}$ and $W^{1/q,q}$, with $0<a\le1$ and $1<q<\infty$, the corresponding criterion is
\begin{equation*}
 \big(q\le3\ \text{and}\ a\ge 1-2/q\big)
             \qquad\text{or}\qquad \big(q>3\ \text{and}\ a\ge 1/2\big).
\end{equation*}
These results resolve Brezis's Open Problem~5.5.
\end{abstract}

\maketitle

\section{Introduction}\label{sec:intro}

Let $\T=\R/(2\pi\Z)$ and $\Sph=\{z\in\C:|z|=1\}$. A continuous map $f\colon\T\to\Sph$ has a representation
\begin{equation*}
 f(x)=e^{\ii(kx+\psi(x))},\qquad k\in\Z,\qquad \psi\in C(\T,\R).
\end{equation*}
The integer~$k$ is its winding number $\deg f$. With normalized measure on~$\T$, write
\begin{equation*}
 \av{u}=\frac1{2\pi}\int_0^{2\pi}u(x)\dd x,\qquad
 \wh u(n)=\av{u(x)e^{-\ii nx}},\quad n\in\Z .
\end{equation*}
For smooth circle-valued maps the winding number is given by
\begin{equation}\label{eq:degree}
 \deg f=\frac1{\ii}\av{\overline f f'}
          =\sum_{n\in\Z}n|\wh f(n)|^2 .
\end{equation}
The frequency index matters in \eqref{eq:degree}, since $n$ and $-n$ carry opposite signs. To ask how far the formula's determination of the winding number persists at lower regularity, we consider the implication
\begin{equation}\label{eq:question}
 |\wh f(n)|=|\wh g(n)|\quad\text{for all }n\in\Z
       \quad\Longrightarrow\quad \deg f=\deg g .
\end{equation}
When the two maps range over the same class, this asks whether the degree is a function of the indexed moduli. With different classes, the question is whether any pair with the stated regularities and a common sequence of moduli must have the same degree.

The degree is also a boundary invariant in variational problems. Brezis, Coron and Lieb~\cite{BCL} studied minimizing harmonic maps with point singularities of prescribed degrees. For the planar Ginzburg--Landau energy, Bethuel, Brezis and H\'elein~\cite{BBH} related the boundary degree to the vortices of minimizers. If $f\in H^{1/2}(\T,\Sph)$ and $u$ is its harmonic extension to the unit disk~$\mathbb D$, its Dirichlet energy is
\begin{equation*}
 \frac{1}{2\pi}\int_{\mathbb D}|\nabla u|^2\dd x
             =\sum_{n\in\Z}|n|\,|\wh f(n)|^2 .
\end{equation*}
Thus the absolute convergence needed in \eqref{eq:degree} is exactly the finite-energy trace condition. Bourgain, Brezis and Mironescu~\cite{BBM} studied lifting and the Ginzburg--Landau equation in this trace space. Millot and Sire~\cite{MS} treated the related half-harmonic energy.

Brezis and Nirenberg~\cite{BN} extended the degree to maps of vanishing mean oscillation, including the critical Sobolev classes $W^{1/p,p}(\T,\Sph)$ for $1<p<\infty$. As recounted by Brezis~\cite{B06}, Gelfand asked in 1996 how the degree relates to the Fourier coefficients. For $f\in H^{1/2}$ the degree series \eqref{eq:degree} converges absolutely and gives the VMO degree~\cite{B97}, \cite{B06}. At lower regularity, Korevaar~\cite{Korevaar} showed in 1999 that convergent symmetric partial sums can give a value different from the winding number of a continuous map.

The autocorrelation records the full sequence of squared moduli in a function of the translation~$t$.
\begin{equation}\label{eq:auto}
 A_f(t)=\av{f(x+t)\overline{f(x)}}
       =\sum_{n\in\Z}|\wh f(n)|^2e^{\ii nt}.
\end{equation}
Its series is absolutely and uniformly convergent. Using an observation of Kahane~\cite{Kahane}, Brezis~\cite{B06}, \cite{B23} established the Riemann summation formula for $f\in W^{1/3,3}(\T,\Sph)$.
\begin{equation}\label{eq:sinc}
 \deg f=\lim_{t\to0}\frac{\imag A_f(t)}{t}
       =\lim_{t\to0}\sum_{n\ne0} n|\wh f(n)|^2
                               \frac{\sin(nt)}{nt}.
\end{equation}
Kahane~\cite{Kahane} proved the formula for H\"older exponents greater than~$1/3$. At exponent~$1/3$ he constructed maps of degree zero with any prescribed real limit in \eqref{eq:sinc}. In their 2007 paper, Bourgain and Kozma~\cite{BK} constructed a pair of continuous maps with equal Fourier moduli and different degrees. For the wider degree theory of Sobolev circle maps see Brezis and Mironescu~\cite{BM}. The work of Brezis, Mironescu and Shafrir~\cite{BMS} studies distances between homotopy classes. Here \eqref{eq:question} asks whether the Fourier modulus map separates those classes under the specified regularities.

Brezis's Open Problem~5.5~\cite{B23} asks whether \eqref{eq:question} holds when both maps lie in either of the following classes.
\begin{equation*}
 C^{0,\alpha},\quad 0<\alpha\le\tfrac13,\qquad
 W^{1/p,p},\quad p>3 .
\end{equation*}
It also asks about pairs with unequal exponents. In the H\"older scale the ranges are $\alpha>1/3$ and $0<\beta\le1/3$. In the Sobolev scale the two spaces are $W^{1/p,p}$ and $W^{1/q,q}$ with $2<p\le3<q$. Formula \eqref{eq:sinc} determines the degree of the more regular map in each pair.

Brezis's Open Problem~5.6~\cite{B23} asks whether a universal linear summation procedure satisfying his axioms can recover the degree by summing the series in \eqref{eq:degree}. Cieszy\'nski~\cite{Ciesz} ruled this out for $0<\alpha<1/3$ and for $p>3$. Frank and Ivanisvili~\cite{FI} proved failure at $\alpha=1/3$, using a signed average of imaginary parts of autocorrelations of degree-zero maps to represent a nonzero multiple of $\sin t$. A counterexample to \eqref{eq:question} requires a pair with equal autocorrelations at every~$t$. On the critical line we construct such a pair with different winding numbers.

\subsection{Main results}\label{sec:main}

In the H\"older scale the critical relation is $2\alpha+\beta=1$. The following construction gives a counterexample at every point of this line with $\beta\le\alpha$.
\begin{theorem}\label{th:pair}
Let $1/3\le\alpha<1/2$ and $\beta=1-2\alpha$. There exist
$f\in C^{0,\alpha}(\T,\Sph)$ and $g\in C^{0,\beta}(\T,\Sph)$ such that
\begin{equation}\label{eq:pair}
 \deg f=1,\qquad \deg g=0,\qquad
 |\wh f(n)|=|\wh g(n)|\quad\text{for every } n\in\Z .
\end{equation}
The same pair can be chosen to satisfy
\begin{equation*}
 \wh f(n)=\wh g(n)\quad(n\notin6\Z),\qquad
 g\in\bigcap_{3<q<\infty}W^{1/q,q}(\T,\Sph).
\end{equation*}
\end{theorem}

In particular, the equal-exponent counterexample belongs to the full space $C^{0,1/3}$. For $\alpha>1/3$ on the critical line, the shared autocorrelation limit in \eqref{eq:sinc} is one and $\deg g=0$. We now state the sharp criteria in the two scales.

\begin{theorem}\label{th:criteria}
The following criteria hold for \eqref{eq:question}.
\begin{enumerate}
\item[\rm (i)] Let $0<\beta\le\alpha\le1$. The implication holds for
every $f\in C^{0,\alpha}$ and $g\in C^{0,\beta}$ if and only if
\begin{equation*}
                         2\alpha+\beta>1 .
\end{equation*}
\item[\rm (ii)] Let $1<p\le q<\infty$. The implication holds for
every $f\in W^{1/p,p}$ and $g\in W^{1/q,q}$ if and only if
\begin{equation*}
                         p\le2\quad\text{or}\quad q\le3 .
\end{equation*}
\end{enumerate}
Whenever the implication fails, the maps can be chosen continuous
and satisfying \eqref{eq:pair}.
\end{theorem}

The mixed scale also has distinct thresholds above and below $q=3$.

\begin{cor}\label{th:cross}
Let $0<a\le1$ and $1<q<\infty$. For $f\in C^{0,a}$ and
$g\in W^{1/q,q}$, implication \eqref{eq:question} holds for every
pair if and only if
\begin{equation}\label{eq:cross}
 \big(1<q\le3\ \text{and}\ a\ge1-2/q\big)
 \qquad\text{or}\qquad
 \big(q>3\ \text{and}\ a\ge1/2\big).
\end{equation}
In all other cases there are continuous counterexamples with
degrees zero and one, in some order.
\end{cor}

\subsection{Outline of the proofs}\label{sec:outline}
For the positive results, equality of the Fourier moduli fixes the squared $L^2$ norm of every increment. The error in approximating the degree by $\imag A_f(t)/t$ is controlled by that squared norm times a sup norm of an increment, divided by the step length. Thus the smoother H\"older map controls the common quadratic factor, and the less regular exponent enters the remaining factor. For Sobolev maps, smoothing and the vanishing mean oscillation control the degree at the endpoints.

For the counterexamples, start with finitely many profiles on~$\R$, each constant outside a bounded interval. A smooth profile supplies the difference of degrees. The other profiles make the sum of autocorrelation differences vanish to high order at zero. For unequal exponents an oscillatory phase near one point supplies the imaginary slope. Reflections and dilations remove the odd spectral terms through the required order, and quadratic phases match the resulting even expansion. For equal exponents the cubic interaction of three quadratic phases in the ratio $1:2:3$ supplies the slope. A partition of unity converts its sum across scales to an integral.

The residual is canceled using convolutions with compactly supported factors on the positive half-line. The common random phase gives decay after inversion and the deterministic phase controls the behavior at the origin. The factors can be cut off and the resulting error expressed through two additional convolutions. This yields profiles with the required regularity and preserves the prescribed degrees.

Concatenating the profiles creates cross terms between distinct intervals. A finite cyclic group records their relative positions. The new means are chosen by a skew-adjoint convolution of the differences, which enforces equality of the Fourier moduli at multiples of six. Separated quadratic coefficients keep the added profiles in the critical H\"older class. The common period of the difference gives equality of the remaining Fourier coefficients.

\subsection{Notation and organization}
Write $C^{0,\alpha}$ for the full H\"older space, $0<\alpha\le1$. For $0<s<1$ and $1<p<\infty$ use the seminorm
\begin{equation*}
 [u]_{s,p}^p=\int_{-\pi}^{\pi}
             \frac{\|\Delta_tu\|_p^p}{|t|^{1+sp}}\dd t,\qquad
 \Delta_tu(x)=u(x+t)-u(x).
\end{equation*}
For $s=1/p$ the denominator is~$|t|^2$. All maps in the stated classes take values in~$\Sph$, almost everywhere in the Sobolev case, and their degree is understood in the VMO sense. Denote the real and imaginary parts by $\real$ and $\imag$. For frequency~$\xi\in\R$ set $\langle\xi\rangle=(1+\xi^2)^{1/2}$. Constants $c,C>0$ may change between estimates, and $X\lesssim Y$ means $X\le CY$.

Section~\ref{sec:reduction} gives the reduction and the assembly on the circle. Sections~\ref{sec:prepare}, \ref{sec:cancel} and \ref{sec:extend} construct the initial family, cancel its residual and extend it to the cyclic group, respectively. Section~\ref{sec:criteria} proves Theorem~\ref{th:criteria} and Corollary~\ref{th:cross}.

\section{Reduction to three propositions}\label{sec:reduction}

The construction first imposes cancellation on a finite family on~$\R$. We then control the cross terms between its members and place them on the circle.

Fix $1/3\le\alpha<1/2$ and $\beta=1-2\alpha$. Choose $\nu$, then an integer~$K$, then $d,\delta$, and finally integers~$L_*,J$ with
\begin{equation}\label{eq:parameters}
 \begin{gathered}
 s=\tfrac12+\alpha=1-\tfrac{\beta}{2},\qquad
 \alpha<\nu<\tfrac12,\qquad K(1-\alpha/\nu)>2\alpha,\\
 0<d<\delta<1-2\nu,\qquad Kd<\nu,\qquad
 L_*>3,\qquad d(J+1)>K+6+L_* .
 \end{gathered}
\end{equation}
The condition on~$K$ will allow division by a vanishing factor of order~$2\alpha$ in Section~\ref{sec:lift}. The restrictions on~$d,\delta,J$ control the one-sided estimates in Section~\ref{sec:halfline}. In particular $K>3\alpha$, $J>L_*$ and $\alpha<\nu<(1-\delta)/2$. Constants may depend on~$\alpha$.

\subsection{Circle-valued maps on the line}\label{sec:pieces}

Write $\F u=\wh u$ for the Fourier transform on~$\R$ and use the conventions
\begin{equation*}
 \wh u(\xi)=\int_\R u(y)e^{-\ii y\xi}\dd y,\qquad
 u(y)=\frac1{2\pi}\int_\R\wh u(\xi)e^{\ii y\xi}\dd\xi,\qquad
 u^\ast(y)=\overline{u(-y)} .
\end{equation*}
Convolution on~$\R$ uses Lebesgue measure. Use the six roots of unity~$\omega_l=e^{2\pi\ii l/6}$, $l=0,\dots,5$, as background values. A profile consists of six pairs of continuous maps $f_l,g_l\colon\R\to\Sph$ with
\begin{equation}\label{eq:profile}
 f_l=g_l=\omega_l\ \text{outside a compact interval},\qquad
 f_l-g_l=D\ \text{independent of }l .
\end{equation}
Its degrees are the sums of the respective winding numbers, obtained by taking the common constant values as the base points of the loops. Set
\begin{equation*}
 U=\frac16\sum_{l=0}^5f_l,\qquad
 V=\frac16\sum_{l=0}^5g_l,\qquad H=\frac{U+V}2 .
\end{equation*}
The sum of the six roots~$\omega_l$ is zero. Thus $U,V,H$ and $D=U-V$ are compactly supported. Substituting $f_l=g_l+D$ gives
\begin{equation}\label{eq:point}
 \frac16\sum_{l=0}^5
 \big(f_l(x)\overline{f_l(y)}-g_l(x)\overline{g_l(y)}\big)
 =U(x)\overline{U(y)}-V(x)\overline{V(y)} .
\end{equation}
Integrating~\eqref{eq:point} at $x=y+t$ over~$y$ gives the autocorrelation difference~$R_{D,H}(t)$ at shift~$t\in\R$
\begin{equation}\label{eq:profileR}
 R_{D,H}=U*U^\ast-V*V^\ast=H*D^\ast+D*H^\ast,\qquad
 \wh R_{D,H}=2\real(\overline{\wh D}\wh H).
\end{equation}
The left side of \eqref{eq:point} vanishes at $x=y$, so $R_{D,H}(0)=0$. Also $R_{D,H}^\ast=R_{D,H}$. For a finite family indexed by~$j$, let~$D_j,H_j$ be the difference and mean of profile~$j$. Add the individual degrees and set $R(t)=\sum_j R_{D_j,H_j}(t)$.

For a real phase $P\in C_c(\R)$, take $(e^{\ii P},1)$ on an interval containing $\supp P$ in its interior. Use a common smooth path from $\omega_l$ to~$1$ before this interval and its reverse after it. Since $P$ vanishes at both ends, the profile has degrees $(0,0)$. With $a=e^{\ii P}-1$, its averages satisfy
\begin{equation*}
 U=\eta+a,\qquad V=\eta,\qquad
 \eta\in C_c^\infty(\R),\quad \eta=1\ \text{near }\supp P .
\end{equation*}
Expanding \eqref{eq:profileR} gives $R_{D,H}=a*a^\ast+a*\eta^\ast+\eta*a^\ast$. For $|t|$ small each convolution involving~$\eta$ integrates over the region where $\eta=1$. Thus $R_{D,H}(t)=G_P(t)$, where
\begin{equation}\label{eq:phase}
 G_P(t)=\int_\R\big(e^{\ii\Delta_tP(y)}-1\big)\dd y
       =(a*a^\ast)(t)+2\real\int_\R a(y)\dd y .
\end{equation}
The formula for~$G_P$ holds for all~$t$. Since $\widehat\eta$ decreases rapidly, $\wh R_{D,H}=|\wh a|^2+O_L(\langle\xi\rangle^{-L})$ for each $L>0$.

Use repetition for positive integer multiplicities and interchange of the maps for negative ones when both sides have the required regularity. For a zero-degree profile, dilation $y\mapsto y/\lambda$ and reflection $y\mapsto-y$ give
\begin{equation*}
 R(t)\mapsto\lambda R(t/\lambda),\quad
 \wh R(\xi)\mapsto\lambda^2\wh R(\lambda\xi),\qquad
 R(t)\mapsto R(-t).
\end{equation*}

\subsection{Estimates on frequency intervals}\label{sec:bands}

Write $\xi=Nz$ for dyadic $N\ge2$. Work on the two bands $1/2\le |z|\le2$, with fixed enlargements such as $1/4\le |z|\le4$. Put $\sigma=3\beta\in(0,1)$ when $\alpha>1/3$. At $\alpha=1/3$ set $\sigma=1/2$ and take all the coefficients of $|Nz|^\sigma$ to be zero.

For each integer $k\ge0$ and interval $I$ in the $z$ variable, define
\begin{equation*}
 \|a\|_{C_z^k(I)}=\max_{0\le j\le k}\sup_{z\in I}|\partial_z^j a(z)| .
\end{equation*}
We omit $I$ when the interval is understood.

We write $m\in\Q_N(A_N)$ on such an interval $I$ if
\begin{equation}\label{eq:Q}
 m(Nz)=\sum_\lambda a_\lambda(z)
 e^{\ii N(q_\lambda z^2+p_\lambda z)+\ii\omega_\lambda |Nz|^\sigma},
 \qquad
 \sum_\lambda\|a_\lambda\|_{C_z^1(I)}\le C A_N .
\end{equation}
The phase coefficients are real and independent of~$z$, with $|q_\lambda|+|\omega_\lambda|\le C_*$ uniformly in~$N$ and~$\lambda$. The linear coefficient~$p_\lambda$ is unrestricted. The sum in \eqref{eq:Q} may be an integral with integrable $C_z^1(I)$ norms. Write $\Q_N^0$ if all $\omega_\lambda=0$. A remainder $O(N^{-a})$ on a band is a pointwise bound.

Under conjugation the coefficients change sign. Products multiply the amplitude bounds and add the bounds on phase coefficients. A fixed dilation uses finitely many neighboring dyadic scales with comparable bounds in our applications. For $\Q_N^0$, translation $z\mapsto z-\eta/N$ changes only the linear and constant parts of the phase.

If $|q_\lambda|\ge c>0$ and $\chi$ is a fixed smooth cutoff on the
interval, then
\begin{equation}\label{eq:vdc}
 \left\|\partial_y^j\F^{-1}
       \big(\chi(\cdot/N)m\big)\right\|_\infty
 \le C N^{j+1/2} A_N,\qquad j=0,1 .
\end{equation}
In the inverse transform the term $Nyz$ is linear in~$z$, so the phase satisfies
\begin{equation*}
 \Psi''(z)=2Nq_\lambda+
  \omega_\lambda\sigma(\sigma-1)N^\sigma |z|^{\sigma-2},
 \qquad |\Psi''(z)|\ge cN
\end{equation*}
for large $N$. Apply van der Corput's estimate~\cite{Stein} with
amplitude $(\ii Nz)^j\chi a_\lambda$ and include the Jacobian~$N$. The constant is uniform in~$p_\lambda$ and in the upper bound for~$|q_\lambda|$ when $|\omega_\lambda|$ is bounded. Absolute integration bounds the contribution of a pointwise error $O(A_N)$ by $O(N^{1+j}A_N)$.

The bounds on the dyadic pieces imply
\begin{equation}\label{eq:dyadic}
 \|u_N\|_\infty+N^{-1}\|u_N'\|_\infty\le C N^{-\gamma}
 \quad\Longrightarrow\quad
 \sum_Nu_N\in C^{0,\gamma}(\R),\quad 0<\gamma<1 .
\end{equation}
Indeed the modulus of continuity is bounded by $C\sum_N N^{-\gamma}\min(1,N|t|)\lesssim |t|^\gamma$. A bounded transform on a fixed compact frequency interval contributes a smooth term with bounded derivatives.

\subsection{The three propositions}\label{sec:three}

Require $f_l\in C^{0,\alpha}$, $g_l\in C^{0,\beta}$ and $g_l-\omega_l\in W^{1/q,q}(\R)$ for every finite~$q>3$. The first proposition fixes the total degrees while making the residual autocorrelation small at zero and controlling its spectrum.

\begin{prop}\label{pr:start}
There is a finite family of profiles with the preceding regularity
and total degrees $(1,0)$ such that
\begin{align}
 |R(t)|&\le C |t|^J \qquad (|t|\le1),\label{eq:flat}\\
 \wh R&\in\Q_N^0(N^{-2})+O(N^{-L_*}),\label{eq:decay}\\
 \wh D_j,\wh H_j&\in\Q_N(N^{-s})+O(N^{-L_*})\qquad\text{for every }j .
 \label{eq:inputs}
\end{align}
\end{prop}

The correction uses a common Fourier multiplier. Fix a smooth real odd function~$\Phi$ equal to $\sgn(\xi)|\xi|^{1-d}$ for $|\xi|\ge2$. Set
\begin{equation}\label{eq:Z}
 Z(\xi)=\exp\big(\ii\Phi(\xi)-\ii\theta(\xi)\big)
\end{equation}
with $\theta$ furnished by Lemma~\ref{lem:random}. On each band decompose a multiplier as
\begin{equation}\label{eq:types}
 m=m_{\rm I}+m_{\rm II}+m_{\rm III},\qquad
 m_{\rm II}=Z a_++Z^{-1}a_- .
\end{equation}
The type~$\mathrm I$ terms are in $\Q_N(N^{-s})$. For type~$\mathrm{II}$ the amplitudes~$a_\pm$ lie in $\Q_N^0(N^{-1}\log(2+N))$. Type~$\mathrm{III}$ has pointwise size $O(N^{-2})$. The total amplitude bounds and~$C_*$ in \eqref{eq:Q} are uniform. Each type has size $O(N^{-s})$.

The next proposition removes the residual and preserves control of the individual transforms.

\begin{prop}\label{pr:cancel}
The family of Proposition~\ref{pr:start} can be enlarged by finitely
many profiles of degrees $(0,0)$ with all components in
$C^{0,\alpha}$ so that
\begin{equation}\label{eq:sum0}
 \sum_j R_{D_j,H_j}(t)=0\quad\text{for every }t\in\R .
\end{equation}
All the resulting $\wh D_j,\wh H_j$ have the representations
\eqref{eq:types} with the same $Z$ satisfying Lemma~\ref{lem:random}.
\end{prop}

Cancellation of the sum in \eqref{eq:sum0} controls the terms from single profiles. To handle terms between distinct profiles, use the cyclic group $\Z_Q=\Z/Q\Z$ for an integer~$Q\ge1$ and its unnormalized Fourier transform
\begin{equation*}
 (\F_Q a)_k=\sum_{j\in\Z_Q}e^{-2\pi\ii kj/Q}a_j,\qquad
 (a*b)_j=\sum_{r\in\Z_Q}a_{j-r}b_r.
\end{equation*}

\begin{prop}\label{pr:extend}
Let $(D_j,H_j)$ be a nonempty finite family of continuous,
compactly supported complex functions on $\R$ satisfying
\eqref{eq:sum0}. Suppose that their Fourier transforms satisfy
\eqref{eq:types}, with \eqref{eq:parameters} and a single $Z$ as in
Lemma~\ref{lem:random}. For each $\ep>0$ the family can be placed
at distinct positions of some $\Z_Q$ and extended to every position
so that, writing $\mathbf d=(\wh D_j)_j$ and
$\mathbf v=(\wh H_j)_j$, one has
\begin{equation}\label{eq:group}
 \real\left(\overline{(\F_Q\mathbf d(\xi))_k}\,(\F_Q\mathbf v(\xi))_k\right)=0
          \qquad (\xi\in\R,\ k\in\Z_Q).
\end{equation}
Each new pair is either $(D_j,0)$ with $D_j$ real or $(0,H_j)$.
The new functions are compactly supported, belong to $C^{0,\alpha}$
and have supremum norm less than $\ep$.
\end{prop}

\subsection{Passage to the circle}
\label{sec:assembly}

\begin{proof}[Proof of Theorem~\ref{th:pair} assuming the three propositions]
The terminal rotations in the assembly will add one turn to each map. To compensate, append to the family of Proposition~\ref{pr:cancel} a common profile $f_l=g_l$ with one component making a smooth turn of degree $-1$. Its difference is zero and its mean is smooth with compact support, so \eqref{eq:sum0} and \eqref{eq:types} persist. The degrees are then $(0,-1)$.

Apply Proposition~\ref{pr:extend} with small~$\ep$. For a new pair $(D,0)$ with $D$ real use
\begin{equation}\label{eq:realizeD}
 (f_\pm,g_\pm)=
 \left(\frac D2\pm\ii\sqrt{1-D^2/4},
             -\frac D2\pm\ii\sqrt{1-D^2/4}\right).
\end{equation}
with opposite signs assigned to $\omega_l,\omega_{l+3}$, $0\le l<3$. Use common antipodal rotations to $\ii,-\ii$ and reverse them after the support. The middle paths stay in their respective open semicircles, each join has zero average over the six components, and \eqref{eq:realizeD} gives $U=D/2$, $V=-D/2$.

For a new pair $(0,H)$ let $\Pi_l$ project orthogonally onto~$\R\omega_l$. Then
\begin{equation*}
 \Psi(z)=\frac16\sum_{l=0}^5\frac{\omega_l+z}{|\omega_l+z|},\qquad
 \Psi(0)=0,\qquad \mathrm d\Psi(0)=I-\frac16\sum_l\Pi_l=\tfrac12 I .
\end{equation*}
The local inverse gives
\begin{equation*}
 z=\Psi^{-1}(H),\qquad
 f_l=g_l=(\omega_l+z)/|\omega_l+z|,\qquad U=V=H .
\end{equation*}
For small~$\un H$ these values stay in open semicircles about the backgrounds. Both realizations have degrees $(0,0)$ and preserve $C^{0,\alpha}$.

For $0\le j<Q$ center the disjoint intervals at
\begin{equation}\label{eq:centers}
                  a_j=\frac{2\pi(j+1/2)}{Q}.
\end{equation}
Choose $\lambda>0$ so that the profiles $(f_{j,l},g_{j,l})((y-a_j)/\lambda)$ equal their backgrounds for $|y-a_j|\ge\pi/(2Q)$. On each of the six copies of $[0,2\pi]$ place these profiles with background~$\omega_l$. In the final free interval rotate from $\omega_l$ to $\omega_{l+1}$ through $2\pi/6$, using a common rotation and $\omega_6=\omega_0$. The averages of the six rotated backgrounds vanish. Concatenate with $x=(2\pi l+y)/6$. The rotations supply the promised turn and the profile differences are independent of~$l$, so
\begin{equation*}
 (\deg f,\deg g)=(0,-1)+(1,1)=(1,0),\qquad
 (f-g)(x+2\pi/6)=(f-g)(x).
\end{equation*}
Thus $\wh f(n)=\wh g(n)$ when $6\nmid n$. At $n=6k$, only the averages~$U_j,V_j$ contribute and the substitution $y=a_j+\lambda Y$ gives
\begin{equation}\label{eq:sampling}
 \begin{pmatrix}\wh f(6k)\\ \wh g(6k)\end{pmatrix}
 =\frac{\lambda e^{-\pi\ii k/Q}}{2\pi}
  \sum_{j=0}^{Q-1}e^{-2\pi\ii kj/Q}
   \begin{pmatrix}\wh U_j(\lambda k)\\ \wh V_j(\lambda k)\end{pmatrix}.
\end{equation}
Insert $U_j=H_j+D_j/2$ and $V_j=H_j-D_j/2$. With $k$ read modulo~$Q$ in the finite transform, \eqref{eq:group} yields
\begin{equation*}
 |\wh f(6k)|^2-|\wh g(6k)|^2
 =2\Big(\frac{\lambda}{2\pi}\Big)^2
 \real\Big(\overline{(\F_Q\mathbf d(\lambda k))_k}
                    (\F_Q\mathbf v(\lambda k))_k\Big)=0 .
\end{equation*}
The maps are smooth joins plus finitely many rescaled compactly supported deviations. Fixed rescalings and finite sums preserve the required H\"older and fractional Sobolev spaces. The original profiles satisfy Proposition~\ref{pr:start}, and for every added profile the Sobolev seminorm is finite by $\int_0^1t^{q\alpha-2}\dd t<\infty$ for $q>3$.
\end{proof}

\section{Construction of the initial family}\label{sec:prepare}

Start with a smooth profile of degrees $(1,0)$. Join the backgrounds to~$1$ as in Section~\ref{sec:pieces}. Take $\vartheta\in C_c^\infty((-1,1))$ increasing to $\pi$ on $[-1,0]$, constant near zero and decreasing to zero on~$[0,1]$. Put $v=e^{-\ii\vartheta}$. Take $(1,v)$ in five pairs and in the sixth pair up to zero. Continue the sixth pair with $(-v,-1)$ up to~$1$ and a common positive half-turn from $(-1,-1)$ to $(1,1)$. The difference in all pairs is $1-v$. The changes of argument in the sixth pair add to
\begin{equation*}
 (0,-\pi)+(\pi,0)+(\pi,\pi)=(2\pi,0).
\end{equation*}
The other pairs have zero degree. Differentiate \eqref{eq:point} for $x=y+t$ at $t=0$ and integrate to obtain
\begin{equation}\label{eq:initial}
 R_{D,H}'(0)=\frac16\sum_{l=0}^5
  \int_\R(f_l'\overline{f_l}-g_l'\overline{g_l})\dd y
                 =\frac{2\pi\ii}{6}.
\end{equation}
Profiles of degrees $(0,0)$ will cancel this derivative and the other Taylor coefficients through order~$J-1$.

\subsection{Quadratic phases and differences}\label{sec:quadratic}

Quadratic phases give the decay of the individual transforms. Fix $0<a_0<b_0<\infty$ and consider real functions of the form
\begin{equation}\label{eq:chirps}
 P(y)=\sum_{n\in\N}n^{-\alpha}
 \left(A_n(y)e^{\ii ny^2/2}+\overline{A_n(y)}e^{-\ii ny^2/2}\right),
\end{equation}
The smooth amplitudes~$A_n$ are supported in $[a_0,b_0]$ and uniformly bounded in every $C^k$ norm. The frequencies range over a finite union~$\N\subset[1,\infty)$ of geometric sequences with ratios greater than one. They may be nonintegral. Splitting at $n=1/r$ gives
\begin{equation}\label{eq:geom}
       \sum_{n\in\N}n^{-\alpha}\min(1,nr)\le C r^\alpha,\qquad r>0,
\end{equation}
and hence $P\in C^{0,\alpha}(\R)$.
\begin{lemma}\label{lem:exp}
For $P$ as in \eqref{eq:chirps}, $\lambda\in\R$ and $L>0$,
\begin{equation*}
             \wh{e^{\ii\lambda P}-1}
                     \in\Q_N^0(N^{-s})+O_L(N^{-L}).
\end{equation*}
\end{lemma}
\begin{proof}
Expand the exponential and fix a frequency tuple and signs in the term of order~$m\ge1$. After factoring out $\prod_{r=1}^m n_r^{-\alpha}$ the integral has the form
\begin{equation}\label{eq:osc}
 \int_\R B(y)e^{\ii k y^2/2-\ii Nzy}\dd y,\qquad
                       k=\sum_{r=1}^m\pm n_r .
\end{equation}
For $1/4\le|z|\le4$ and suitable $0<c<C$,
\begin{align*}
 \|B\|_{C^l}&\le C_l^m(1+m)^l,\\
 |k|\notin[cN,CN]&\quad\Longrightarrow\quad
 \inf_{[a_0,b_0]}|ky-Nz|\gtrsim N+|k| .
\end{align*}
Integration by parts in the nonstationary range gives $O(C_L^m(1+m)^{C_L}N^{-L})$. For $cN\le|k|\le CN$, completing the square gives
\begin{equation*}
 e^{-\ii N^2z^2/(2k)}
 \int_\R B(Y+Nz/k)e^{\ii kY^2/2}\dd Y .
\end{equation*}
After extracting the displayed phase, the $z$ derivative acts only on $B(Y+Nz/k)$ and costs the bounded factor~$N/k$. The second derivative estimate therefore bounds the amplitude in $C_z^1$ by $C^m(1+m)^C N^{-1/2}$. Also $cN\le|k|\le\sum_{r=1}^m n_r$, so
\begin{gather*}
 \max_{1\le r\le m}n_r\ge cN/m,\\
 \sum_{\substack{(n_1,\ldots,n_m)\in\N^m\\ \max_{1\le r\le m}n_r\ge cN/m}}
      \prod_{r=1}^m n_r^{-\alpha}
 \le m\Big(\sum_{\substack{n\in\N\\ n\ge cN/m}}n^{-\alpha}\Big)
       \Big(\sum_{n\in\N}n^{-\alpha}\Big)^{m-1}
 \lesssim C^m m^{1+\alpha}N^{-\alpha}.
\end{gather*}
The signs contribute at most~$2^m$ choices. Summing the two bounds with $|\lambda|^m/m!$ gives the stated estimate since $s=1/2+\alpha$.
\end{proof}

Products of increments give extra decay when distinct frequencies are separated. Assume their larger-to-smaller ratios are at least $\Lambda>b_0/a_0$. For $m\ge2$ set
\begin{equation*}
 I_m(t)=\int_\R(\Delta_tP(y))^m\dd y,\qquad
 I_m^\circ(t)=I_m(t)-(1+(-1)^m)\int_\R P(y)^m\dd y .
\end{equation*}
The subtracted term is the value of $I_m$ for large $|t|$, so
$I_m^\circ$ has compact support independent of $m$.

\begin{lemma}\label{lem:gain}
Let $m\ge5$ and let the separation condition above hold. For every
fixed $L>0$, $\wh{I_m^\circ}$ has a pure quadratic representation
with amplitude sum bounded by
\begin{equation}\label{eq:gain}
                 C_L^m(1+m)^{C_L}N^{-1-3\alpha}
\end{equation}
and a pointwise error at most $C_L^m(1+m)^{C_L}N^{-L}$.
For $m=4$ the same estimate holds with an additional factor
$\log(2+N)$ in \eqref{eq:gain}. The estimates also hold for
products of $m$ differences of functions as in \eqref{eq:chirps},
with the same support, uniform amplitude bounds and separation
on the union of their frequencies. For products the subtracted
constant is $(1+(-1)^m)\int_\R\prod_r P_r(y)\dd y$.
\end{lemma}

\begin{proof}
Set $x=y+t$ and take $1/4\le z\le4$ by conjugation. In the product case let~$\N$ be the union of the frequency sets. The terms depending only on~$x$ or only on~$y$ give the subtracted constant. Every mixed term has support in~$[a_0,b_0]^2$ and Fourier factor $e^{-\ii Nz(x-y)}$. The frequency weights are summable. In the estimates below we suppress factors $C_L^m(1+m)^{C_L}$.

Call a frequency large when $n_r\ge\epsilon N/m$. All other frequencies together have sum less than~$\epsilon N$. For small enough~$\epsilon$, a term with at most one large frequency has one nonstationary variable. With at least three large frequencies, apply the completion of the square from Lemma~\ref{lem:exp} in each variable. The terms with both quadratic coefficients comparable to~$N$ contribute at most
\begin{equation*}
 N^{-1}\Big(\sum_{n\in\N,\ n\ge\epsilon N/m}n^{-\alpha}\Big)^3
       \lesssim m^{3\alpha}N^{-1-3\alpha}.
\end{equation*}
All nonstationary terms contribute $O(N^{-L})$.

With exactly two large frequencies, a stationary contribution requires one in~$x$ and one in~$y$, with opposite signs. Write the quadratic part as $(k_1x^2-k_2y^2)/2$. Choose $a'<a_0<b_0<b'$ with $b'/a'<\Lambda$. Unless both $Nz/k_i$ are in~$[a',b']$, at least one phase derivative has modulus $\gtrsim N+|k_i|$ on the support, including the case~$k_i=0$. If both lie in this interval, then $k_1,k_2>0$ and
\begin{equation*}
 \frac{n_i}{N}\in[z/b'-\epsilon,z/a'+\epsilon],\qquad
 \sup_{1/4\le z\le4}\frac{z/a'+\epsilon}{z/b'-\epsilon}<\Lambda .
\end{equation*}
Separation gives $n_1=n_2=n\in[cN,CN]$. Fix $c,C$ from the support and take $2\epsilon<c$. For the whole $z$ interval, retain exactly the opposite-sign pairs of equal frequency $n\in[cN,CN]$ on opposite sides. For each discarded term one can choose the nonstationary variable at each~$z$.

Regroup the remaining $m-2$ factors into differences, ordered by frequencies $L_1\ge L_2\ge\cdots$. The two large amplitudes keep the support in~$[a_0,b_0]^2$. Set
\begin{equation*}
                         \rho=N^{-1/2}+mL_1/N .
\end{equation*}
For a small frequency~$l$, split the difference of $B(\cdot)e^{\pm\ii l(\cdot)^2/2}$ into an amplitude difference and a phase difference. Their sum is $x-y$ times
\begin{equation}\label{eq:divdifference}
 e^{\pm\ii l x^2/2}\int_0^1 B'(y+r(x-y))\dd r \pm\ii l\frac{x+y}{2}B(y)\int_0^1 e^{\pm\ii l(\tau x^2+(1-\tau)y^2)/2}\dd\tau .
\end{equation}
Use \eqref{eq:divdifference} on a set~$E$ of $r\le2$ factors and expand the others. After removing the quadratic phase, the resulting amplitude satisfies
\begin{equation}\label{eq:rho}
 \|a\|_{C_z^1}\lesssim N^{-1}\rho^r\prod_{l\in E} l ,
\end{equation}
where the product counts frequencies with multiplicity.
The large pair ensures $k_i\asymp N$ and $|k_1-k_2|\le2mL_1$ even with the interpolated phases. Translate by the stationary points to obtain
\begin{equation*}
 x-y=X-Y+\lambda(z),\qquad
 \lambda(z)=Nz(1/k_1-1/k_2),\qquad
 \|\lambda\|_{C_z^1}\le CmL_1/N .
\end{equation*}
Extract the constant phase $N^2z^2(1/k_2-1/k_1)/2$. A monomial $X^iY^j$ with $1\le i+j\le2$ allows one integration by parts using
\begin{equation*}
 X e^{\ii k_1X^2/2}=(\ii k_1)^{-1}\partial_X e^{\ii k_1X^2/2}
\end{equation*}
or the identity in~$Y$. The two second derivative estimates then give $O(N^{-2})$ for each nonconstant monomial and $O(N^{-1})$ for the constant term. For a nonseparable amplitude the first estimate also bounds the $Y$ derivative before the second integration. The $z$ derivative acts on the translated amplitude and $\lambda$. Since $\|\lambda\|_{C_z^1}\lesssim\rho$ and $\rho^2\ge N^{-1}$, this gives \eqref{eq:rho}.

For either of two selected small factors use the divided difference when $l\rho\le1$ and the direct expansion otherwise. The choices depend on the frequencies, so the amplitude bounds hold in $C_z^1$ on the full interval. This gives a factor~$\min(1,l\rho)$ for each selected frequency. If $L_1\le\sqrt N$, sum these gains on $L_1,L_2$ using \eqref{eq:geom} and $\rho\le (1+m)N^{-1/2}$. This costs $O((1+m)^{2\alpha}N^{-\alpha})$. For $L_1>\sqrt N$ and $m\ge5$, apply the gains to~$L_2,L_3$ and sum to obtain
\begin{equation}\label{eq:largegain}
  \sum_{\substack{L_1\in\N\\ \sqrt N<L_1<\epsilon N/m}}
      L_1^{-\alpha}(CmL_1/N)^{2\alpha}
                  \lesssim m^\alpha N^{-\alpha}.
\end{equation}
For $m=4$ only~$L_2$ can be used when $L_1>\sqrt N$. Each $L_1$ contributes $O(m^\alpha N^{-\alpha})$, and there are $O(\log(2+N))$ choices. Sum the remaining weights and count the at most~$m^5$ choices of distinguished indices. The integration factor~$N^{-1}$ and the two equal large weights $\sum_{n\in\N,\ n\asymp N}n^{-2\alpha}=O(N^{-2\alpha})$ give \eqref{eq:gain}.
\end{proof}

We eliminate the fourth order term by an integer combination
when $\alpha>1/3$ and by a sum over signs when $\alpha=1/3$.

\subsection{The case \texorpdfstring{$1/3<\alpha<1/2$}{of unequal exponents}}
\label{sec:strict}

When $\alpha>1/3$, place a rapidly oscillating phase near one point on the less regular side. Its cubic increment will supply the slope needed to cancel \eqref{eq:initial}. Put
\begin{equation}\label{eq:roughpar}
 \gamma=1-3\beta,\qquad a=\beta/\gamma,\qquad b=3a,\qquad
 \gamma=\frac1{1+b},\qquad W(u)=\sin u+\sin(2u).
\end{equation}
Let $\chi$ be a real smooth compactly supported function equal to
one near zero. For $\tau\in\R$ and $c>0$ put
\begin{equation*}
 P_\tau(x)=
 \begin{cases}
 c\chi(x)x^a W(x^{-b}+\tau),&x>0,\\
 0,&x\le0,
 \end{cases}
 \qquad v_\tau=e^{\ii P_\tau}.
\end{equation*}
The pair $(1,v_\tau)$ contributes $-G_{P_\tau}$ near zero and has degrees $(0,0)$.

\begin{lemma}\label{lem:rough}
The functions $v_\tau-1$ belong to $C^{0,\beta}(\R)$ and to
$W^{1/q,q}(\R)$ for every finite $q>3$. Moreover,
\begin{equation}\label{eq:roughslope}
 \lim_{t\downarrow0}t^{-1}\imag G_{P_\tau}(t)
                    =\frac{c^3 b\log2}{2(1+b)}.
\end{equation}
\end{lemma}
\begin{proof}
Near zero, for $t>0$,
\begin{equation*}
 |\Delta_tP_\tau(x)|\lesssim t^a\quad (|x|\le t),\qquad
 |\Delta_tP_\tau(x)|\lesssim\min(x^a,t x^{a-b-1})\quad(x\ge t).
\end{equation*}
Away from zero the increment is $O(t)$ on a fixed compact set. Splitting at $x=t^\gamma$ and using $a\gamma=\beta$ gives
\begin{equation}\label{eq:roughdiff}
 \un{\Delta_t P_\tau}\le Ct^\beta,\qquad
 \|\Delta_t P_\tau\|_q^q\le C_qt^{q\beta+\gamma}
               = C_qt^{1+(q-3)\beta}\quad(3\le q<\infty).
\end{equation}
The chord estimate $|\Delta_tv_\tau|\le|\Delta_tP_\tau|$ and the integrability of $t^{(q-3)\beta-1}$ for $q>3$ give the asserted regularity.

The linear term integrates to zero. By \eqref{eq:roughdiff} with $q=5$, the sine expansion gives
\begin{equation*}
 \imag G_{P_\tau}(t)=-\tfrac16\int_\R(\Delta_tP_\tau)^3\dd x
                         +O(t^{1+2\beta}).
\end{equation*}
Put $x=t^\gamma y$, $z_t=t^{-3\beta}y^{-b}+\tau$,
$u=-by^{-1-b}$. Locally uniformly on $0<y<\infty$,
\begin{equation*}
 t^{-\beta}\Delta_tP_\tau(t^\gamma y)
      =cy^a\big(W(z_t+u)-W(z_t)\big)+o(1).
\end{equation*}
On compact subintervals of $(0,\infty)$, integration by parts in~$y$ removes each nonconstant harmonic in~$z_t$. The constant term follows from the product of the squared first harmonic with the second harmonic in the cube, namely
\begin{equation*}
 \frac1{2\pi}\int_0^{2\pi}(W(z+u)-W(z))^3\dd z
                   =3\big(\sin u-\tfrac12\sin(2u)\big).
\end{equation*}
For $x\ge t$ the rescaled cube is bounded by $C\min(y^{3a},y^{3a-3(1+b)})\in L^1(0,\infty)$. The region $|x|\le t$ contributes $O(t^{3a})$ after division by~$t$. Since $3\beta+\gamma=1$, the substitution $r=by^{-1-b}$ with $y^{3a}\dd y=-br^{-2}\dd r/(1+b)$ gives
\begin{align*}
 \lim_{t\downarrow0}\frac{\imag G_{P_\tau}(t)}t
 &=\frac{c^3b}{2(1+b)}\int_0^\infty
            \frac{\sin r-\tfrac12\sin(2r)}{r^2}\dd r,\\
 \int_0^\infty\frac{\sin r-\tfrac12\sin(2r)}{r^2}\dd r
 &=\int_0^\infty\frac{\cos r-\cos(2r)}r\dd r
 =\lim_{\epsilon\downarrow0}\frac12\log\frac{4+\epsilon^2}{1+\epsilon^2}
 =\log2 .
\end{align*}
The last limit follows by inserting $e^{-\epsilon r}$ and
integrating in the frequency from $1$ to $2$.
\end{proof}

Matching by real phases requires an even spectrum to the stated order. The following symmetrization of the rough profiles preserves the sum of their imaginary slopes.

\begin{lemma}\label{lem:even}
For some common $c>0$ there is a finite family of dilates and
reflections $v$ of the $v_\tau$, with repetitions, such that
\begin{equation*}
 \sum_v\lim_{t\downarrow0}\frac1t
  \imag\big((v-1)*(v-1)^\ast\big)(t)=\frac{2\pi}6,\qquad
 \wh{v-1}\in\Q_N(N^{-s})+O(N^{-L_*}).
\end{equation*}
For a smooth positive even function $P_0$ on $\R$,
\begin{align}
 \sum_v|\wh{v-1}(\xi)|^2&=P_0(\xi)+O(|\xi|^{-J-2})
                 \quad (|\xi|\to\infty),\label{eq:spectral}\\
 P_0(\xi)&\sim c_0|\xi|^{-2s},\qquad c_0>0,\notag\\
 |\partial_\xi^jP_0(\xi)|&\le C_j\langle\xi\rangle^{-2s-j}
                        \qquad(j\ge0).\label{eq:symbol}
\end{align}
\end{lemma}
\begin{proof}
Fix $A>J+2$ and integers $l,P$ with $l>A$ and $(P+1)a>l/\gamma+1$.
Expand $v_\tau-1$ through order $P$. The terms are
\begin{equation}\label{eq:roughmonomial}
 \frac{(\ii c)^j}{j!}\,w_{j,k}\,e^{\ii k\tau}
 \one_{x>0}\chi(x)^j x^{ja}e^{\ii kx^{-b}},\qquad
 W(u)^j=\sum_{|k|\le2j}w_{j,k}e^{\ii ku}.
\end{equation}
For $0\le i\le l$ the derivatives near zero satisfy
\begin{equation*}
 |\partial^iP_\tau(x)|\lesssim_i x^{a-i/\gamma},\quad
 E_P=P_\tau^{P+1}F_P(P_\tau),\quad
 |\partial^iE_P(x)|\lesssim_{P,i} x^{(P+1)a-i/\gamma},
\end{equation*}
with $F_P$ smooth. The choice of~$P$ gives $E_P\in W^{l,1}(\R)$, so $\wh E_P(\xi)=O(r^{-l})$ with $r=|\xi|$.

For $k\xi<0$, set $x=x_0z$ with $x_0=(|k|b/r)^\gamma$. Then
\begin{equation*}
 kx^{-b}-\xi x=-\sgn(\xi)rx_0\,\phi(z),\qquad
 \phi(z)=z+z^{-b}/b,\quad \phi'(1)=0,\quad\phi''(1)=1+b .
\end{equation*}
The stationary point at~$z=1$ lies where the cutoff is one for large~$r$. Stationary phase~\cite{Stein} gives the leading term, with the scalar coefficient in \eqref{eq:roughmonomial} suppressed,
\begin{equation}\label{eq:stationary}
 \sqrt{\frac{2\pi}{1+b}}\,
 (|k|b)^{\gamma(ja+1/2)}r^{-1/2-\gamma(ja+1/2)}
 e^{-\ii\sgn(\xi)((1+1/b)rx_0+\pi/4)} .
\end{equation}
The later terms gain powers of $(rx_0)^{-1}$ with the same phase. Outside a fixed neighborhood of the stationary point, or on the entire support if $k\xi>0$, use dyadic intervals $x\asymp X$. After rescaling each interval, the phase derivative is bounded below in modulus by a constant times $rX+|k|X^{-b}$, and higher derivatives are $O_j(rX+|k|X^{-b})$. After $h$ integrations by parts the sum is bounded by
\begin{equation*}
 \sum_{X\lesssim1} X^{1+ja}(rX+|k|X^{-b})^{-h}
                         \lesssim_h r^{-h(1-\gamma)}
\end{equation*}
over dyadic $X$. For $k=0$, inserting $e^{-\epsilon x}$ and
integrating by parts away from zero gives the endpoint term
$\Gamma(1+ja)(\ii\xi)^{-1-ja}$ on the principal branch, up to
$O(r^{-A})$. As
\begin{equation*}
 \tfrac12+\gamma(ja+\tfrac12)=s+(j-1)\beta,\qquad
 rx_0=(|k|b)^\gamma r^{3\beta},
\end{equation*}
truncation at order $A$ gives the required $\Q_N$ bound, also
for the first $z$ derivative of the amplitudes at $\xi=Nz$.

Choose an integer $M>4P$, $\tau_h=2\pi h/M$ and $c>0$ with
\begin{equation*}
 \sum_{h=0}^{M-1} e^{\ii(k-k')\tau_h}=M\one_{k=k'}
 \quad(|k|,|k'|\le2P),\qquad
 \frac{Mc^3b\log2}{2(1+b)}=\frac{\pi}{3} .
\end{equation*}
The average in the angle eliminates all products between different harmonics. For each surviving nonzero harmonic the phase cancels in the square. Its products of terms of orders $j$ and $j'$ have exponents $2s+(j+j'-2)\beta+3h\beta$, $h\ge0$. The leading square has the same positive coefficient~$c_0$ on both half-axes. Because $2s=2-\beta$, only the leading $1$--$2$ cross terms can contribute an odd part through exponent~$2$. The zero harmonic has strictly higher decay in the square. For $\xi>0$,
\begin{equation*}
 w_{1,-1}=w_{1,-2}=\ii/2,\qquad
 w_{2,-1}=1/2,\qquad w_{2,-2}=-1/4 .
\end{equation*}
The two factors from \eqref{eq:stationary} have joint weight $|k|^{\gamma(3a+1)}=|k|$. The cross coefficient vanishes by $1/2+2(-1/4)=0$. Conjugating the coefficients gives the same cancellation for $\xi<0$.

To eliminate an odd term $\sgn(\xi)r^{-2-e}$ with $0<e<J$, replace the current family by two copies and one reflected copy dilated by $\rho=2^{-1/e}$. The multipliers of the odd coefficient, the sum of slopes and the leading even coefficient are respectively
\begin{equation*}
              2-\rho^{-e}=0,\qquad 2-1=1,\qquad
              2+\rho^{2-2s}>0 .
\end{equation*}
Each operation preserves the zero coefficients already obtained. Extend the remaining even expansion from large~$r$ by a smooth even cutoff to a positive constant near zero. This gives \eqref{eq:spectral}--\eqref{eq:symbol}.
\end{proof}

We now match~$P_0$ by real phases of H\"older exponent~$\alpha$. To retain the quadratic term in their autocorrelations, choose an integer $m_0\ge2$ with $(2m_0+2)\alpha\ge J$ and integers~$w_l$, $1\le l\le m_0$, satisfying
\begin{equation}\label{eq:weights2}
 K_2=\sum_lw_l l^2>0,\qquad
            \sum_l w_l l^{2r}=0\quad(2\le r\le m_0).
\end{equation}
The determinant of $(l^{2r})_{r,l=1}^{m_0}$ is $\prod_l l^2\prod_{i<j}(j^2-i^2)\ne0$. Solve with $K_2=1$ over~$\mathbb Q$ and clear the denominators.
Choose a nonnegative $\chi_*\in C_c^\infty((1/2,2))$ so that $\sum_{j\in\Z}\chi_*(2^{-j}\xi)^2=1$ for $\xi>0$. Begin with a cutoff whose positive set covers the half-axis under dyadic dilations, then divide by the square root of the sum of squares of its dilates. For $N=2^j$ with $j\ge j_0\ge1$, set on $\xi>0$
\begin{equation}\label{eq:packet}
 \wh u_N(\xi)=\chi_*(\xi/N)
         \sqrt{P_0(\xi)/(2K_2)}\,e^{-\ii\xi^2/(2N)}
\end{equation}
and extend by $\wh u_N(-\xi)=\overline{\wh u_N(\xi)}$, so $u_N$ is real. Choose a real cutoff $\psi\in C_c^\infty((a_0,b_0))$ equal to one near $\supp\chi_*$, with $0<a_0<b_0$. Take an integer~$m_1$ with $2^{m_1}>\max\{4,b_0/a_0\}$ and, for $0\le c<m_1$, put
\begin{equation*}
                    h_c=\sum_{j\equiv c\bmod m_1,\ j\ge j_0}
                                      \psi u_{2^j}.
\end{equation*}
After $\xi=Nz$ the phase on the positive band is $Ny^2/2-N(z-y)^2/2$. The bounds \eqref{eq:symbol} and the positive leading coefficient of~$P_0$ give
\begin{equation*}
 \big\|\chi_*(z)\sqrt{P_0(Nz)}\big\|_{C_z^k([1/2,2])}
          \lesssim_k N^{-s}.
\end{equation*}
Translate the integration variable to $z-y$. Each $y$ derivative then falls on the translated amplitude. The Jacobian and the second derivative estimate give $N^{1/2-s}=N^{-\alpha}$, so the cutoffs and their conjugate terms yield \eqref{eq:chirps}. Within each class the frequency ratio~$2^{m_1}$ exceeds~$b_0/a_0$.

On $\supp(1-\psi)$ the phase derivative has modulus $N|z-y|\gtrsim N(1+|y|)$ for $z\in\supp\chi_*$. Integration by parts gives $(1-\psi)u_N=O_A(N^{-A})$ in every Schwartz seminorm. The tails therefore sum in~$\Sch$, and the uncut transforms within each class have disjoint supports. For large~$|\xi|$ the omitted scales $j<j_0$ also vanish. The identity for the sum of squared cutoffs gives
\begin{equation}\label{eq:matched}
                2K_2\sum_c|\wh h_c(\xi)|^2
                      =P_0(\xi)+O_A(|\xi|^{-A})
                            \quad (|\xi|\to\infty).
\end{equation}

Use the phases $l h_c$ and $-l h_c$ with signed multiplicity~$w_l$. Both sides are $C^{0,\alpha}$, allowing interchange. Since $h_c$ is real, the convention in Section~\ref{sec:pieces} gives $h_c^\ast(y)=\overline{h_c(-y)}=h_c(-y)$. For small~$|t|$ the contribution at fixed~$c$ is
\begin{align}
 2\sum_lw_l\int_\R\big(\cos(l\Delta_th_c)-1\big)
 &=-K_2\int_\R(\Delta_th_c)^2+O(|t|^{(2m_0+2)\alpha})\notag\\
 &=2K_2\big((h_c*h_c^\ast)(t)-(h_c*h_c^\ast)(0)\big)
       +O(|t|^J). \label{eq:cos}
\end{align}
Let~$E$ be the sum of the higher cosine terms with their values at infinity subtracted. The first possible order is $2m_0+2$ by \eqref{eq:weights2}. The series converges uniformly on a common compact set. Lemma~\ref{lem:gain}, summed with the Taylor coefficients, gives
\begin{equation*}
 \wh E\in\Q_N^0(N^{-1-3\alpha})+O(N^{-L_*}),\qquad
 E(t)=E(0)+O(|t|^J).
\end{equation*}
Include the initial profile and use $(1,v)$ for every member~$v$ of Lemma~\ref{lem:even}. The global Fourier identity from \eqref{eq:phase} gives, for each $A>0$,
\begin{equation*}
 \wh{R-E}
   =2K_2\sum_{c=0}^{m_1-1}|\wh h_c|^2
        -\sum_v|\wh{v-1}|^2+O_A(\langle\xi\rangle^{-A}).
\end{equation*}
The rapidly decreasing term includes the initial profile and smooth joins. By \eqref{eq:spectral} and \eqref{eq:matched}, $\wh{R-E}=O(|\xi|^{-J-2})$, so $R-E\in C^J$. This and $1+3\alpha\ge2$ give \eqref{eq:decay}. For \eqref{eq:inputs} use Lemmas~\ref{lem:exp} and~\ref{lem:even}.

The remainder~$E(t)-E(0)$ has order~$J$. By \eqref{eq:point}, \eqref{eq:initial} and Lemma~\ref{lem:even}, $R(0)=0$ and $\imag R'(0)=\pi/3-\pi/3=0$. The symmetry $R^\ast=R$ therefore yields
\begin{equation}\label{eq:jet}
            R(t)=\sum_{j=2}^{J-1}a_jt^j+O(|t|^J),\qquad
                     a_j=(-1)^j\overline{a_j}.
\end{equation}

\subsection{The case \texorpdfstring{$\alpha=\beta=1/3$}{of equal exponents}}
\label{sec:equal}

Use phases on fixed intervals to cancel the slope of the initial profile. The three frequencies in the ratio~$1:2:3$ supply a linear term through their cubic interaction. Choose an integer $L>1+2+3$ and $1<\Lambda_0<3/2$. Take finitely many nonnegative smooth functions~$a_\ell$ supported in compact subintervals of $(0,\infty)$ with endpoint ratio below~$\Lambda_0$ and
\begin{equation}\label{eq:cubes}
 \sum_\ell\sum_{j\in\Z}L^{-2j}a_\ell(u/L^j)^3=u^{-2},\qquad u>0.
\end{equation}
For this purpose cover $\R/(\log L)\Z$ by intervals of length less than $\log\Lambda_0$. Lift nonnegative smooth cutoffs to~$\R$ and divide by the cube root of the sum of their cubed translates. The resulting~$\eta_\ell$ give
\begin{equation*}
 \sum_{\ell,j}\eta_\ell(x-j\log L)^3=1,\qquad
 a_\ell(u)=u^{-2/3}\eta_\ell(\log u).
\end{equation*}

For fixed $\ell$ define
\begin{equation}\label{eq:resonant}
 h_c(y)=a_\ell(y)\sum_{j\ge0} L^{-j/3}
               \cos(cL^j y^2/2+\theta_c),\qquad c=1,2,3,
 \qquad \theta_1+\theta_2-\theta_3=\pi/2 .
\end{equation}
The union of the three frequency sets is separated by the ratio $\min(3/2,L/3)=3/2$, so Lemmas~\ref{lem:exp} and~\ref{lem:gain} apply for each~$\ell$. Choose $m_0\ge2$ with $(2m_0+3)/3\ge J$. The Vandermonde argument for \eqref{eq:weights2} gives integers~$w_l$, $1\le l\le m_0$, with
\begin{equation}\label{eq:weights3}
 K_3=\sum_l w_l l^3>0,\qquad
          \sum_l w_l l^{2r+1}=0\quad(2\le r\le m_0).
\end{equation}
For each $l,\ell$ and $\ep\in\{-1,1\}^3$, use the phase $lA\sum_{c=1}^3\ep_c h_c$ with signed multiplicity $w_l\ep_1\ep_2\ep_3$, where $A\in\R$. Summing over the signs retains precisely the monomials odd in each of the three variables. At the lowest order,
\begin{equation*}
 \sum_{\ep}\ep_1\ep_2\ep_3\Big(\sum_c\ep_c x_c\Big)^3
                     =2^3\,3!\,x_1x_2x_3 .
\end{equation*}
By \eqref{eq:weights3} the contribution near zero is
\begin{equation}\label{eq:cubic}
 -8\ii K_3 A^3 T(t)+O(|t|^J),\qquad
 T(t)=\sum_\ell\int_\R
          \Delta_t h_1(y)\Delta_t h_2(y)\Delta_t h_3(y)\dd y .
\end{equation}
The higher terms start at order $2m_0+3$, so their transforms after subtraction of the constants at infinity lie in $\Q_N^0(N^{-2})+O(N^{-L_*})$ by Lemma~\ref{lem:gain}. The cubic~$T$ has zero value at infinity: the pure terms cancel because its order is odd. In the proof of Lemma~\ref{lem:gain} the only retained terms with two large frequencies require those frequencies to be equal. The three frequency sets in~$T$ are disjoint, so its retained terms have three large frequencies and gain $N^{-3\alpha}N^{-1}=N^{-2}$. This gives \eqref{eq:decay}, while Lemma~\ref{lem:exp} gives \eqref{eq:inputs}.

To identify the slope of~$T$, center each difference at~$y$ with arguments $y\pm t/2$. Let $\kappa_c=\pm cL^{j_c}$ be the signed frequencies and $j_*=\max_c j_c$. The only resonant triples are
\begin{equation}\label{eq:res}
 j_1=j_2=j_3=j,\qquad
          (\kappa_1,\kappa_2,\kappa_3)=\pm L^j(1,2,-3),
\end{equation}
Outside \eqref{eq:res} the terms at level~$j_*$ sum to a nonzero integer times~$L^{j_*}$. The lower levels have total size at most $6L^{j_*-1}$. For each choice of~$\epsilon_c=\pm1$ and small~$|t|$, the nonresonant phases satisfy
\begin{equation*}
 \Big|\sum_c\kappa_c\Big|\ge(1-6/L)L^{j_*},\qquad
 \Big|\partial_y\sum_c\tfrac12\kappa_c(y+\epsilon_ct/2)^2\Big|
                         \gtrsim L^{j_*},
\end{equation*}
because the supports stay away from zero. After $k$ derivatives in~$t$ and $h$ integrations by parts in~$y$ the bound per triple is $C_{k,h}L^{(k-h)j_*}$. There are $O((1+j_*)^2)$ triples at level~$j_*$. Taking $h>k$ gives a smooth sum whose first three Taylor coefficients vanish by the three differences.

For the resonant triples the $y^2$ and $t^2$ terms cancel. First replace all translated amplitudes by~$a_\ell(y)$. With
\begin{equation*}
                  F(u)=\sin u+\sin(2u)-\sin(3u).
\end{equation*}
the product of the three exponential differences for the positive choice in \eqref{eq:res} is
\begin{equation*}
       8\ii\sin(u/2)\sin u\sin(3u/2)=2\ii F(u),
                \qquad u=L^jty .
\end{equation*}
Multiplying by $e^{\ii\pi/2}/8$ and adding the conjugate yields
\begin{equation}\label{eq:resmain}
 -\frac12\sum_\ell\sum_{j\ge0}L^{-j}
                         \int_\R a_\ell(y)^3 F(L^jty)\dd y .
\end{equation}
Adding the terms with $j<0$ changes \eqref{eq:resmain} by a smooth $O(t^3)$ function. For derivatives of order $k=0,1,2$, use $F^{(k)}(u)=O(u^{3-k})$ near zero. For $k\ge3$ the weights $L^{(k-1)j}$ are summable over $j<0$. Substituting $u=L^jy$ and using \eqref{eq:cubes} converts the extended sum to
\begin{equation}\label{eq:linear}
 -\frac12\int_0^\infty F(tu)\frac{\dd u}{u^2}
                   =-\frac{3\log3-2\log2}{2}\,t .
\end{equation}
Indeed, integration by parts reduces the constant to
\begin{equation*}
 \int_0^\infty\frac{\cos u-\cos(3u)+2(\cos(2u)-\cos(3u))}{u}\dd u
                           =\log3+2\log(3/2) .
\end{equation*}

It remains to account for the translated amplitudes. In the resonant terms the linear phase is $\pm(\epsilon_1+2\epsilon_2-3\epsilon_3)L^jty/2$. Taylor expansion of the product of amplitudes through order~$J-1$ has remainder $O(|t|^J\sum_{j\ge0}L^{-j})$. Its terms after order zero have the form
\begin{equation}\label{eq:scale}
 t^r F_r(t),\qquad F_r(t)=\sum_{j\ge0}L^{-j} f_r(L^j t),
                         \qquad 1\le r<J.
\end{equation}
Each $f_r$ is a finite sum of integrals against linear phases with smooth compactly supported amplitudes, so all its derivatives are bounded. At order one the two undifferentiated factors still contribute differences at zero phase. Hence $f_1(0)=0$ and $tF_1(t)=o(t)$ by uniform convergence.

Set $\D R(t)=L^{-1}R(Lt)$. Then $L^{-1}F_r(Lt)=F_r(t)-f_r(t)$,
so
\begin{equation}\label{eq:annihilate}
 (\D-L^r)(t^rF_r(t))=-L^r t^r f_r(t).
\end{equation}
Consequently
\begin{equation*}
 \mathcal P(X)=\prod_{r=1}^{J-1}(X-L^r)\in\Z[X],\qquad
 \mathcal P(\D)t=\mathcal P(1)t,\qquad \mathcal P(1)\ne0 .
\end{equation*}
For each $r$, the factor $\D-L^r$ sends its term to a smooth function with zero derivative at zero, using $f_1(0)=0$ when $r=1$. The remaining factors commute and preserve this property. Since $\mathcal P$ has integer coefficients, its action on the entire signed family in \eqref{eq:cubic} is realized by dilation, repetition and interchange. These operations preserve \eqref{eq:decay}, \eqref{eq:inputs} and the order~$J$ of the remainder. Choose $A\in\R$ by
\begin{equation*}
       4K_3 A^3(3\log3-2\log2)\mathcal P(1)=-2\pi/6 .
\end{equation*}
It follows from \eqref{eq:initial}, \eqref{eq:cubic} and
\eqref{eq:linear} that adding the initial profile now gives
\eqref{eq:jet} also for $\alpha=\beta=1/3$.

\subsection{Cancellation of the remaining Taylor coefficients}
\label{sec:jets}

\begin{proof}[Completion of the proof of Proposition~\ref{pr:start}]
In both cases the remaining Taylor coefficients have the parity in \eqref{eq:jet}. To cancel them, take $0\le\eta\in C_c^\infty(\R)$, $\eta\not\equiv0$, and choose $c$ so that the supports of $\eta(y)$ and $\eta((y-c)/2)$ are disjoint. Set
\begin{equation*}
 \vv'(y)=\eta(y)-\tfrac12\eta((y-c)/2),\qquad
 \int_\R(\vv')^k=(1+(-1)^k2^{1-k})\int_\R\eta^k .
\end{equation*}
The integral of~$\vv'$ vanishes, so $\vv$ can be chosen compactly supported. The integrals for $k\ge2$ are nonzero. With $G=G_{B\vv}$, \eqref{eq:phase} gives $G(0)=G'(0)=0$ and
\begin{equation*}
 G^{(k)}(0)=(\ii B)^k\int_\R(\vv')^k+P_{k-1}(B),\qquad
                     \deg P_{k-1}\le k-1 .
\end{equation*}
Choose $B\in\R$ outside the finite root set for $2\le k<J$.

Take opposite copies at each of $J-2$ distinct scales $\lambda_j>0$. Vary the scale of just the positive copy at each position. The real coordinates of the resulting jets are obtained by multiplying the $k$th derivative by~$\ii^{-k}$. The Jacobian entries are
\begin{equation*}
 \ii^{-k}\partial_{\lambda_j}\partial_t^k
     [\lambda_j G(t/\lambda_j)]_{t=0}
 =(1-k)\ii^{-k}G^{(k)}(0)\lambda_j^{-k}.
\end{equation*}
The determinant is a nonzero multiple of $\prod_j\lambda_j^{-2}\prod_{i<j}(\lambda_j^{-1}-\lambda_i^{-1})$. The inverse function theorem therefore realizes $(-\ii^{-k}k!a_k/n)_{2\le k<J}$ for a sufficiently large integer~$n$. Repeat this family $n$ times to obtain \eqref{eq:flat}. The added profiles are smooth with degrees $(0,0)$, preserving \eqref{eq:decay} and \eqref{eq:inputs}.

For every compactly supported $C^{0,\alpha}$ deviation the $q$th increment moment is $O(|t|^{q\alpha})$. Since $q\alpha>1$ when $q>3$, all the smoother profiles, including any interchanged pairs, satisfy the additional Sobolev condition. Lemma~\ref{lem:rough} supplies that condition for the less regular phases.
\end{proof}

\section{Exact cancellation of the sum of autocorrelations}
\label{sec:cancel}

For the family of Proposition~\ref{pr:start}, the sum~$R$ satisfies $R^\ast=R$ and $R(0)=0$. It suffices to factor its restriction to the positive half-line, with the sign chosen to cancel~$R$. Put
\begin{equation}\label{eq:half}
 r=-\one_{(0,\infty)}R,\qquad r+r^\ast=-R .
\end{equation}
In each convolution factorization of~$r$ on $[0,\infty)$, reflect the real factor to obtain the profile difference and use the other factor for its mean. The two functions can then be realized on opposite sides of zero.

\subsection{A uniform oscillatory integral estimate}\label{sec:uniform}

We need a single choice of~$Z$ for all bands, including the larger quadratic coefficients introduced in Section~\ref{sec:extend}. The deterministic phase~$\Phi$ will also control the behavior on the left of the origin in Lemma~\ref{lem:jet}.

\begin{lemma}\label{lem:random}
There is a smooth real odd function $\theta$ such that, for
$|\xi|\ge2$ and every integer $j\ge0$,
\begin{equation}\label{eq:theta}
 |\theta^{(j)}(\xi)|\le C_j |\xi|^{-j\delta}\log(2+|\xi|).
\end{equation}
With this choice, for every $0\le C_0<\infty$, every integer $m$ with
$1\le|m|\le3$ and every interval $I$ contained in either component
of $\{z:1/4\le|z|\le4\}$,
\begin{equation}\label{eq:rand}
 \sup_{\substack{p,q\in\R\\|\omega|\le C_0}}
 \left|\int_I e^{\ii N(qz^2+pz)+\ii\omega|Nz|^\sigma}
                     Z(Nz)^m\dd z\right|
 \le C_{\theta,C_0}N^{-(1-\delta)/2}\sqrt{\log(2+N)} .
\end{equation}
For an additional amplitude $a\in C^1(I)$ the bound is multiplied
by $C\|a\|_{C_z^1(I)}$.
\end{lemma}

\begin{proof}
Take a real $\vv\in C_c^\infty(\R)$ with $\sum_{l\in\Z}\vv(u-l)^2=1$, by normalizing translates of a cutoff. For independent standard real Gaussians~$G_l$, set on $\xi\ge2$
\begin{equation}\label{eq:gauss}
 \theta(\xi)=\sqrt{A_0\log(2+\xi)}
         \sum_{l\in\Z}G_l\vv(\xi^{1-\delta}-l),\qquad A_0>1-\delta .
\end{equation}
Extend with a smooth cutoff near zero and odd reflection. The Gaussian tail bound and Borel--Cantelli give $|G_l|\lesssim\sqrt{\log(3+|l|)}$ almost surely for every~$l$. The rescaled translates have bounded overlap and \eqref{eq:theta} follows by differentiation.

For fixed parameters let~$X$ denote the integral in \eqref{eq:rand}. On either band the variance of $\theta(Nz)$ is $A_0\log(2+|Nz|)$ for large~$N$. Thus
\begin{equation*}
 \mathbb E e^{-\ii m\theta(Nz)}=(2+|Nz|)^{-m^2A_0/2},\qquad
 |\mathbb E X|\lesssim N^{-A_0/2}.
\end{equation*}
Partition $I$ into intervals $I_l$ on which
$l\le|Nz|^{1-\delta}<l+1$. Then
\begin{equation*}
 \#\{l:I_l\ne\varnothing\}\lesssim N^{1-\delta},\qquad
 \max_l|I_l|+\sum_l|I_l|^2\lesssim N^{-1+\delta}.
\end{equation*}
Compact support of~$\vv$ confines the Gaussian indices on~$I_l$ to $|k-l|\le M_0$ for a fixed~$M_0$. Grouping the intervals modulo an integer greater than~$2M_0$ gives independence within each class. After centering, their real and imaginary parts have absolute value bounded by $2|I_l|$. Apply Hoeffding's inequality~\cite{Hoeffding} to each class and sum the probability bounds to obtain
\begin{equation*}
 \mathbb P\{|X-\mathbb E X|>B N^{-(1-\delta)/2}\sqrt{\log N}\}
                      \le C N^{-cB^2}.
\end{equation*}

To make the bound uniform, take $\mu_p>\mu_q>2$ and $\ell>1+(1-\delta)/2$. For $|p|\le N^{\mu_p}$, $|q|\le N^{\mu_q}$ and $|\omega|\le C_0$ use mesh~$N^{-\ell}$ in the three coefficients and the two endpoints. The number of mesh points and the maximum error between a point and its approximation are bounded by
\begin{equation*}
 C_{C_0}N^{\mu_p+\mu_q+5\ell},\qquad
 C N^{1-\ell}=o(N^{-(1-\delta)/2}),
\end{equation*}
Take $cB^2>\mu_p+\mu_q+5\ell$. The union bound is summable over dyadic~$N$, so Borel--Cantelli gives the required estimate in the covered range. Intersect the probability-one events for integer bounds~$C_0$ and for both half-axes and $1\le|m|\le3$.

For larger coefficients keep $N(qz^2+pz)$ as the phase. By \eqref{eq:theta}, the remaining factor has supremum norm one and total variation $O_{\theta,C_0}(N\log(2+N))$. Applying the second or first derivative estimate, respectively, gives
\begin{align*}
 |q|>N^{\mu_q}\quad&\Longrightarrow\quad
 |X|\lesssim N^{(1-\mu_q)/2}\log(2+N),\\
 |q|\le N^{\mu_q},\ |p|>N^{\mu_p}\quad&\Longrightarrow\quad
 |X|\lesssim N^{-\mu_p}\log(2+N),
\end{align*}
since $|2qz+p|\gtrsim|p|$ in the second range for large~$N$. Both bounds are stronger than \eqref{eq:rand}. Bounded scales are absorbed in the constant. For the amplitude assertion integrate by parts using the primitive of the integrand starting at the left endpoint of~$I$. The subinterval estimate bounds this primitive uniformly, so the cost is at most $\|a\|_\infty+|I|\|a'\|_\infty$, including when $a$ depends on~$\theta$.
\end{proof}

Fix a realization satisfying all these bounds. Using the same~$Z$ on every band, Lemma~\ref{lem:random} with the cutoff of \eqref{eq:vdc} gives, for $a\in\Q_N(A_N)$ and $1\le|m|\le3$,
\begin{equation}\label{eq:randblock}
 \|\partial_y^j\F^{-1}(\chi(\cdot/N)Z^m a)\|_\infty
       \le C N^{j+(1+\delta)/2} A_N\sqrt{\log(2+N)},\qquad j=0,1 .
\end{equation}
The constant is uniform in the linear and quadratic coefficients. When $A_N=N^{-1}\log(2+N)$, the right side is $O(N^{j-\nu})$ by \eqref{eq:parameters}.

\subsection{Factorization on the positive half-line}\label{sec:halfline}

The time cutoff preserves the quadratic form of the spectrum at a logarithmic cost.
\begin{lemma}\label{lem:cuttime}
For $r$ in \eqref{eq:half} one has
\begin{equation}\label{eq:rhat}
                 \wh r\in\Q_N^0(N^{-2}\log(2+N))+O(N^{-3}).
\end{equation}
\end{lemma}
\begin{proof}
Smooth the step $-\one_{(0,\infty)}$ within $|t|\le N^{-1/2}$ using a rescaled smooth transition. Multiply by a compactly supported cutoff equal to one near $\supp R$ to obtain~$\zeta_N$. By \eqref{eq:flat} and integration by parts,
\begin{align*}
 \|r-\zeta_NR\|_1&\lesssim N^{-(J+1)/2},\\
 |\wh\zeta_N(\eta)|&\lesssim_l
 \min\{1,|\eta|^{-1},N^{(l-1)/2}|\eta|^{-l}\}\quad(l\ge1).
\end{align*}
Thus for fixed $0<\eta_c<1/4$ and every $A>0$,
\begin{equation*}
 \|\wh\zeta_N\|_1\lesssim\log(2+N),\qquad
 \int_{|\eta|>\eta_cN}|\wh\zeta_N(\eta)|\dd\eta\lesssim_A N^{-A}.
\end{equation*}
In $(2\pi)^{-1}\wh\zeta_N*\wh R$ the part with $|\eta|>\eta_cN$ is bounded by the tail above times $\|R\|_1$. For $|\eta|\le\eta_cN$, translation $z\mapsto z-\eta/N$ stays on the same enlarged half-band. It preserves the amplitude bound and the quadratic coefficient in \eqref{eq:decay}, changing the linear coefficient to $p-2q\eta/N$. Integrate the bounds against~$|\wh\zeta_N|$. The error is $O(N^{-3})$ since $N^{-(J+1)/2}+N^{-L_*}\log(2+N)=O(N^{-3})$.
\end{proof}

First factor $r$ on all of~$\R$. Use opposite powers of the same~$Z$ so that the product of the multipliers is~$\wh r$. Define the tempered distributions $b,w$ by
\begin{equation}\label{eq:bw}
 \wh b(\xi)=\langle\xi\rangle^{-1}Z(\xi)^{-1},\qquad
 \wh w(\xi)=\langle\xi\rangle Z(\xi)\wh r(\xi).
\end{equation}
The identity $Z(-\xi)=\overline{Z(\xi)}$ gives a real~$b$. Equations \eqref{eq:rhat} and \eqref{eq:randblock} give dyadic pieces of size $O(N^{-\nu})$ with derivatives $O(N^{1-\nu})$. Here the pointwise error in~$\wh r$ contributes $O(N^{-1})$ after multiplication by $\langle\xi\rangle$ and inversion. By \eqref{eq:dyadic}, $b,w\in C^{0,\nu}(\R)$. For the two kernels and $j,l\ge0$,
\begin{equation*}
 \big|\partial_\xi^l\big(\xi^j\langle\xi\rangle^{\pm1}Z^{\pm1}\big)\big|
       \lesssim_{j,l}\langle\xi\rangle^{j\pm1-ld},
\end{equation*}
by $\delta>d$ and \eqref{eq:theta}. Repeated integration by parts shows that the inverse kernels are smooth off zero with rapidly decreasing derivatives at infinity. The second kernel is convolved with the compactly supported~$r$ to give~$w$. Thus $b,w\in L^1$ and $b*w=r$.

To cut the factors at zero, we need matching Taylor coefficients from the left and a bound on the remainder on the right. Write $f^{(j)}(0-)=\lim_{y\uparrow0} f^{(j)}(y)$ for the left-hand limit at zero.

\begin{lemma}\label{lem:jet}
Both $b$ and $w$ have continuous derivatives through order $K+4$
on $(-\infty,0]$ from the left. For $f=b,w$ one has
\begin{equation}\label{eq:rightjet}
       f(y)-\sum_{j=0}^{K-1}f^{(j)}(0-)\frac{y^j}{j!}
                           =O(y^K)\qquad(y\downarrow0).
\end{equation}
\end{lemma}

\begin{proof}
For the smooth dyadic pieces $b_N,w_N$ we show that for large~$N$,
\begin{equation}\label{eq:oneside}
 |\partial_y^jb_N(y)|+|\partial_y^jw_N(y)|
      \le C_jN^{-L_*},\qquad y\le c_1N^{-d},\quad 0\le j\le K+4 .
\end{equation}
On either band $\Phi'(\xi)=(1-d)|\xi|^{-d}\asymp N^{-d}$. Choose $c_1>0$ small and $C_1>0$ large. For $y\le c_1N^{-d}$,
\begin{align*}
 y-\Phi'(\xi)&\le-c_1N^{-d},\\
 y-z+\Phi'(\xi)&\le-z/2\qquad(z>C_1N^{-d}).
\end{align*}
These are the phase derivatives for $b_N$ and for the second kernel translated by~$z$ in the convolution with~$r$. For $0\le z\le C_1N^{-d}$, absolute integration bounds the latter contribution by
\begin{equation}\label{eq:nearr}
 N^{2+j}\int_0^{C_1N^{-d}}|r(z)|\dd z
           \lesssim N^{2+j-d(J+1)}\le N^{-L_*}
\end{equation}
by \eqref{eq:flat} and \eqref{eq:parameters}.
For either nonstationary phase $\Psi$,
\begin{equation*}
 \big|\partial_\xi^l(1/\Psi')\big|\lesssim_l N^{d-l},\qquad
 \big|\partial_\xi^le^{\pm\ii\theta}\big|
               \lesssim_l N^{-l\delta}\log^l(2+N).
\end{equation*}
With $M$ integrations by parts the bound is $O(N^{2+j-(\delta-d)M}\log^M(2+N))$, times~$\|r\|_1$ for the integral involving~$r$. Take $(\delta-d)M>K+6+L_*$ to obtain \eqref{eq:oneside}. The derivative series up to order~$K+4$ then converge uniformly on $(-\infty,0]$.

For $y>0$ small put $N_y=(c_1/y)^{1/d}$. Taylor's formula applies with the bound \eqref{eq:oneside} throughout $[0,y]$ for $N\le N_y$. For $N>N_y$ use the global bound $O(N^{-\nu})$ for the values and \eqref{eq:oneside} for the derivatives at~$0$. Including the low frequencies gives
\begin{align*}
 \left|f(y)-\sum_{j<K}f^{(j)}(0-)\frac{y^j}{j!}\right|
 &\lesssim y^K+\sum_{N>N_y}(N^{-\nu}+N^{-L_*})\\
 &\lesssim y^K+y^{\nu/d}+y^{L_*/d}\lesssim y^K ,
\end{align*}
by \eqref{eq:randblock} and $Kd<\nu<L_*$.
\end{proof}

For $f=b,w$ replace its left part by zero and subtract the left Taylor polynomial on the right. Take real cutoffs $\rho,\eta\in C_c^\infty(\R)$ with $\rho=1$ near zero and $\eta=1$ on a neighborhood of $\supp\rho$, $\supp r$ and all possible nonsmooth points of~$b,w$. Define
\begin{equation}\label{eq:plus}
 f_+(y)=\one_{y>0}\eta(y)
     \left(f(y)-\rho(y)\sum_{j=0}^{K+4}f^{(j)}(0-)\frac{y^j}{j!}\right),
                   \qquad f=b,w .
\end{equation}
By \eqref{eq:rightjet}, $f_+\in C_c^{0,\nu}(\R)$ is supported in $[0,\infty)$ and is $O(y^K)$ at zero. Near zero, $f-f_+$ equals~$f$ on the left and its Taylor polynomial on the right. Derivatives through order~$K+4$ match, and away from the cutoff region the tails decrease rapidly. Thus $f-f_+\in W^{K+4,1}(\R)$ and
\begin{equation}\label{eq:pluserr}
                  \wh{f_+}-\wh f=O(\langle\xi\rangle^{-K-4}).
\end{equation}
The error $E=r-b_+*w_+$ is compactly supported. Since $\wh b\wh w=\wh r$, the difference bounds \eqref{eq:pluserr} give
\begin{equation*}
 \supp E\subset[0,\infty),\qquad
 \wh E=O(\langle\xi\rangle^{-K-4}),\qquad E\in C_c^{K+2}(\R).
\end{equation*}
Here the $C^{K+2}$ regularity follows from $|\xi|^{K+2}\wh E\in L^1$. To express~$E$ as two additional convolutions on the half-line, fix $a>0$ and put for $l=0,1$
\begin{equation}\label{eq:twokernels}
 b_l=(e^{-ly}\one_{[0,a]}(y))^{*2},\qquad
 (\partial_y+l)^2 b_l=(\delta_0-e^{-la}\delta_a)^{*2}.
\end{equation}
The two polynomials $(1-z)^2$ and $(1-e^{-a}z)^2$ have distinct roots. Hence real polynomials~$p_l$ of degree at most one satisfy
\begin{equation}\label{eq:bezout}
        p_0(z)(1-z)^2+p_1(z)(1-e^{-a}z)^2=1 .
\end{equation}
Let $\tau_a u(y)=u(y-a)$ and $w_l=p_l(\tau_a)(\partial_y+l)^2E$. The second identity in \eqref{eq:twokernels} holds in distributions and gives $b_l*w_l=p_l(\tau_a)(1-e^{-la}\tau_a)^2E$. Summing via \eqref{eq:bezout} gives
\begin{equation}\label{eq:factor}
                    r=b_+*w_++b_0*w_0+b_1*w_1 .
\end{equation}
Each $b_l$ is Lipschitz, vanishes at zero and satisfies $\wh b_l=O(\langle\xi\rangle^{-2})$. The formula for~$w_l$ uses derivatives and right translations of~$E$, so $w_l\in C_c^K(\R)$ with support in $[0,\infty)$. It is $O(y^K)$ at zero and $\wh w_l=O(\langle\xi\rangle^{-K-2})$.

\subsection{Realization by circle-valued maps}\label{sec:lift}

\begin{proof}[Proof of Proposition~\ref{pr:cancel}]
For $j\in\{+,0,1\}$ let $(b_j,w_j)$ be the corresponding pair in \eqref{eq:factor}. Choose $\lambda_j>0$ small and a positive integer~$n_j$ to be fixed below. Prescribe
\begin{equation}\label{eq:DH}
 D_j=\lambda_j b_j^\ast,\qquad H_j=w_j/(\lambda_j n_j).
\end{equation}
The real function~$b_j$ satisfies $b_j^\ast(y)=b_j(-y)$. Choose $\lambda_j$ with $\un{D_j}<1$. Since $D_j$ is supported on the left, $H_j$ on the right and both vanish at zero, use the three antipodal copies of \eqref{eq:realizeD} on the left. Their values at zero are $\ii$ and $-\ii$ with multiplicity three.

On the right we need to divide the prescribed mean by a factor of order~$t^{2\alpha}$. If $w\in C^{0,\nu}([0,1])$ and $w(t)=O(t^K)$ at zero, then
\begin{equation}\label{eq:divide}
 v(t)=t^{-2\alpha}w(t)\quad(t>0),\qquad v(0)=0,\qquad
 v\in C^{0,\alpha}([0,1]).
\end{equation}
Indeed, for $0<h\le t/2$ and $t+h\le1$,
\begin{align*}
 |\Delta_hv(t)|&\lesssim
 t^{-2\alpha}\min(h^\nu,t^K)+h t^{K-2\alpha-1}\\
 &\le h^\alpha\big(t^{K(1-\alpha/\nu)-2\alpha}
                                       +t^{K-3\alpha}\big).
\end{align*}
The first term uses $\min(h^\nu,t^K)\le h^\alpha t^{K(1-\alpha/\nu)}$ and the second uses $h\le t/2$. The resulting powers of~$t$ are positive by \eqref{eq:parameters}. If $h>t/2$, the pointwise bound gives $O((t+h)^{K-2\alpha})=O(h^\alpha)$.

Choose a compactly supported function $0\le u\le u_*$, smooth for $t>0$ and equal to $ct^\alpha$ near zero for $c>0$. Take $u$ positive on $(0,T_0)$ for some $T_0>\sup\supp w_j$. Set
\begin{equation*}
  \tau=u^2,\qquad Y=\frac{3H_j}{2\tau},\qquad
                  z_\pm=\pm\ii(1-\tau)+\tau Y ,
\end{equation*}
Put $Y=0$ where $\tau=0$. Fix $0<\eta_0<1$ and choose $u_*>0$ small. Equation \eqref{eq:divide} gives $Y\in C^{0,\alpha}$, and increasing~$n_j$ gives $\un Y\le\eta_0$. Then
\begin{align*}
 1-|z_\pm|^2&=\tau\big(2-\tau\mp2(1-\tau)\imag Y-\tau|Y|^2\big),\\
 |z_\pm\mp\ii|&\le(1+\eta_0)u_*^2 .
\end{align*}
The bracket is at least $2(1-\eta_0)-O(u_*^2)>0$, and
$|z_\pm|$ stays away from zero. For each sign take two common
values $f_l=g_l$ given by
\begin{equation}\label{eq:four}
       \frac{z_\pm}{|z_\pm|}
           \left(|z_\pm|+\epsilon\ii\sqrt{1-|z_\pm|^2}\right),
                            \qquad \epsilon\in\{-1,1\}.
\end{equation}
Leave one value at~$\ii$ and one at~$-\ii$. The square root in \eqref{eq:four} is $u$ times a smooth function of~$\tau,Y$. The four paths are $C^{0,\alpha}$, start and finish at $\pm\ii$, and stay within distance $(1+\eta_0)u_*^2+C_{\eta_0}u_*<1$ of those points. Their average together with the two fixed values is $(2z_++2z_-)/6=H_j$. Attach the antipodal joins of Section~\ref{sec:assembly} to obtain degrees $(0,0)$.

Use $n_j$ copies of the profile for each $j\in\{+,0,1\}$. The factor~$\lambda_j$ from~$D_j$ and the $n_j$ copies cancel the denominator of~$H_j$ in \eqref{eq:DH}. By \eqref{eq:profileR} and \eqref{eq:factor},
\begin{equation*}
 \sum_{j\in\{+,0,1\}} n_j R_{D_j,H_j}
 =\sum_{j\in\{+,0,1\}}\big(b_j*w_j+(b_j*w_j)^\ast\big)
 =r+r^\ast=-R .
\end{equation*}
For $j=+$, \eqref{eq:bw} and \eqref{eq:pluserr} give
\begin{equation*}
 \wh{b_+^\ast}=\langle\xi\rangle^{-1}Z+O(\langle\xi\rangle^{-K-4}),\qquad
 \wh{w_+}=\langle\xi\rangle Z\wh r+O(\langle\xi\rangle^{-K-4})
\end{equation*}
The leading part of $\wh{b_+^\ast}$ has type~$\mathrm{II}$. In the formula for~$\wh{w_+}$, the quadratic part of~$\wh r$ in \eqref{eq:rhat} gives type~$\mathrm{II}$, and multiplication of its pointwise remainder by $\langle\xi\rangle$ gives $O(N^{-2})$. This remainder and the cutoff errors are of type~$\mathrm{III}$, as are the pairs $j=0,1$ by their decay after \eqref{eq:factor}. The original pairs satisfy \eqref{eq:inputs}. Every type~$\mathrm{II}$ term uses the same~$Z$.
\end{proof}

\section{Extension to a finite cyclic group}\label{sec:extend}

For a fixed real frequency, skew-adjoint convolution makes the required real part vanish at every finite Fourier mode. We construct the kernel so that, after convolution, the original means reappear and the means vanish at the added positions reserved for real differences.

\subsection{A skew-adjoint convolution}\label{sec:skew}

Let~$Q_0$ be the size of the original family, and take two disjoint sets~$\A,\B$ of auxiliary positions with $m=|\A|+|\B|$. A position in the convolution below has at most $h_*=3$ auxiliary occurrences. Choose integers
\begin{equation*}
 P>2h_*,\qquad M>2h_*\sum_{l=0}^{m-1}P^l,\qquad Q=MQ_0 .
\end{equation*}
Place the original family on $L_0=M\Z_Q$. Identify $\A\cup\B$ with the positions $P^l$, $0\le l<m$. Let~$\mathcal V=\Z_Q\setminus(L_0\cup\A\cup\B)$ be the set of vacant positions.

Fix $\xi\in\R$. Set $d_h=\wh D_h(\xi)$, $v_h=\wh H_h(\xi)$
for $h\in L_0$. For $i\in\A\cup\B$ choose $d_i,\lambda_i$ with
\begin{equation}\label{eq:duals}
           \sum_{i\in\A}\lambda_i d_i
        =  \sum_{i\in\B}\lambda_i d_i=1 .
\end{equation}
Set $d_j=0$ at vacant positions. By \eqref{eq:profileR} and \eqref{eq:sum0}, the scalar $\aaa=\sum_{h\in L_0}\overline{v_h}d_h$ is purely imaginary. Define the kernel by
\begin{equation}\label{eq:kernel}
 \begin{aligned}
 \K_{h-i}&=\tfrac12 v_h\lambda_i
                &&(h\in L_0,\ i\in\A\cup\B),\\
 \K_{i-j}&=\tfrac12\aaa\overline{\lambda_i}\lambda_j
                &&(i\in\A,\ j\in\B),\\
 \K_{-r}&=-\overline{\K_r}
                &&\text{for the indices just assigned},
 \end{aligned}
\end{equation}
and set it to zero at all other indices. The extended means are $\K*\mathbf d$.

\begin{lemma}\label{lem:group}
The prescriptions in \eqref{eq:kernel} are consistent, and
\begin{equation}\label{eq:values}
 (\K*\mathbf d)_h=v_h\quad(h\in L_0),\qquad
 (\K*\mathbf d)_i=0\quad(i\in\A\cup\B).
\end{equation}
At each vacant position the number of products in $\K*\mathbf d$, after
expansion of $\aaa$, is bounded by a constant depending only on
$Q_0$. In each such product no auxiliary index occurs with both
signs in its expression for the position.
\end{lemma}

\begin{proof}
First compare two signed sums of at most~$h_*$ auxiliary powers that agree modulo~$M$. Their difference $\sum_l a_lP^l$ satisfies
\begin{equation*}
 |a_l|\le2h_*,\qquad \Big|\sum_l a_lP^l\Big|<M,\qquad
 2h_*\sum_{r<l}P^r\le P^l-1 .
\end{equation*}
A largest nonzero digit would dominate all lower ones. Hence all $a_l$ vanish. For a kernel index containing an original position, the remaining subgroup element is then determined in~$\Z_Q$. This proves consistency.

At $h\in L_0$ the terms have the form $(h-i)+i$. At $i\in\A$ they have the form $(i-h)+h$ or $(i-j)+j$ for $j\in\B$. Summing by \eqref{eq:duals},
\begin{align*}
 (\K*\mathbf d)_h&=\tfrac12v_h\sum_{i\in\A\cup\B}\lambda_i d_i=v_h,\\
 (\K*\mathbf d)_i&=\tfrac12\overline{\lambda_i}\aaa
                 \Big(-1+\sum_{j\in\B}\lambda_jd_j\Big)=0.
\end{align*}
For $i\in\B$ interchange $\A,\B$ and use $-\overline\aaa=\aaa$.

A cancellation between opposite occurrences can produce only $(h-i)+i=h$, $(i-j)+j=i$ or $(j-i)+i=j$, all occupied positions. The term $(i-h)$ already has positive auxiliary sign. Thus at a vacant position the net digits determine the auxiliary indices with multiplicities, up to permutations. There are finitely many kernel patterns, with at most $h_*!$ permutations in each. After expanding~$\aaa$, each remaining index ranges over the $Q_0$ original positions.
\end{proof}

Conjugating the finite transform and replacing $r$ by~$-r$ gives $\overline{(\F_Q\K)_k}=-(\F_Q\K)_k$. Hence
\begin{equation}\label{eq:skew}
 \real\big(\overline{(\F_Q\mathbf d)_k}\,(\F_Q(\K*\mathbf d))_k\big)
          =|(\F_Q\mathbf d)_k|^2\real(\F_Q\K)_k=0.
\end{equation}
It remains to realize the dual coefficients at every real frequency while producing compactly supported, small auxiliary differences and vacant means.
\subsection{Quadratic phases at the auxiliary positions}
\label{sec:aux}

Divide the contributions among~$B$ copies per class of frequency windows, with $B$ a large positive integer. Choose even real $\chi_j$, $j\ge0$, satisfying
\begin{equation}\label{eq:windows}
 \sum_{j\ge0}\chi_j^2=1,\qquad
 \supp\chi_j\subset\{2^{j-1}<|\xi|<2^{j+1}\}\quad(j\ge1),
 \qquad \chi_0\in C_c^\infty(\R).
\end{equation}
Use a nonnegative $\chi_*$ with the normalization preceding \eqref{eq:packet}, and set $\chi_j(\xi)=\chi_*(2^{-j}|\xi|)$ for $j\ge1$. For $\chi_0$ take the square root of the sum of squares of those dilates with $j\le0$, extended by one near zero. The sum is one for $|\xi|\le1$. Near the outer transition it is the square of the nonnegative $j=0$ window, so its square root is smooth. For $j\ge1$ we have $|\partial_\xi^l\chi_j|\lesssim_l 2^{-jl}$.

Choose an integer $r_*$ with $2^{r_*}>4$. Use the singleton $\{0\}$ and the residue classes modulo~$r_*$ among $j\ge1$. The windows in each class have disjoint supports. For each $\G\in\{\A,\B\}$ reserve two positions for the correction in Section~\ref{sec:compact} and assign the remaining positions to the window classes, with~$B$ positions per class. Write~$\mathcal I_\G$ for all positions assigned to classes in~$\G$. Thus $m=2((1+r_*)B+2)$. For $i\in\mathcal I=\mathcal I_\A\cup\mathcal I_\B$, let~$C_i$ be its class.

By \eqref{eq:windows}, there are constants $\kappa_\pm>0$ such that
\begin{equation*}
 \supp\chi_j\cap\{N/2\le|\xi|\le2N\}\ne\varnothing,\ j\ge1
 \quad\Longrightarrow\quad
              \kappa_-\le N/2^j\le\kappa_+ .
\end{equation*}
Let~$C_*$ bound the original phase coefficients in \eqref{eq:Q}. To maintain nonzero curvature in the vacant products, choose $R_*>1$ and $c_{\min}>0$ independently of~$B$ such that
\begin{equation*}
 \eta_*=\kappa_--(h_*-1)\kappa_+/R_*>0,\qquad
                        \eta_*c_{\min}>h_*C_* .
\end{equation*}
For $i\in\mathcal I$, set $c_i=c_{\min}R_*^{\ell(i)}$ with
distinct nonnegative integers $\ell(i)$.

The phases of the two multipliers at the same index are opposite, so they cancel in their product. With $b_s(\xi)=\langle\xi\rangle^{-s}$, put for $i\in\mathcal I$
\begin{equation}\label{eq:prelim}
\begin{aligned}
 \phi_{ij}(\xi)&=c_i\sgn(\xi)\xi^2/2^j\quad(j\ge1),
                      \qquad \phi_{i0}=0,\\
 d_i^0&=B^{-1/2}b_s\sum_{j\in C_i}\chi_j e^{\ii\phi_{ij}},\\
 \lambda_i^0&=B^{-1/2}b_s^{-1}\sum_{j\in C_i}\chi_j e^{-\ii\phi_{ij}} .
\end{aligned}
\end{equation}
At the correction positions $i_l$ in either set, use $d_{i_l}^0=\epsilon_0\wh b_l$ and $\lambda_{i_l}^0=0$ for $l=0,1$, with the kernels of \eqref{eq:twokernels}. Fix $\epsilon_0>0$ with $\|\epsilon_0 b_l\|_\infty<\ep/4$. Disjoint supports within each class give
\begin{equation*}
 \lambda_i^0d_i^0=B^{-1}\sum_{j\in C_i}\chi_j^2,\qquad
 \sum_{i\in\G}\lambda_i^0d_i^0=\sum_{j\ge0}\chi_j^2=1
 \quad(\G=\A,\B),
\end{equation*}
The first identity is for $i\in\mathcal I$. The $\chi_j$ are even and the $\phi_{ij}$ odd, so each auxiliary~$d_i^0$ has Hermitian symmetry. Retain the prescribed differences and set the vacant differences to zero. With $\mathbf d^0,\K^0$ the resulting vector and kernel, write
\begin{equation*}
 D_i^0=\F^{-1}d_i^0\quad(i\in\mathcal I),\qquad
 W_r^0=\F^{-1}\big((\K^0*\mathbf d^0)_r\big)\quad(r\in\mathcal V).
\end{equation*}

\begin{lemma}\label{lem:small}
There is a constant independent of $B$ and $Q$ such that
\begin{equation}\label{eq:small}
      \max_{i\in\mathcal I}\|D_i^0\|_{C^{0,\alpha}(\R)}
      +\max_{r\in\mathcal V}\|W_r^0\|_{C^{0,\alpha}(\R)}
                                  \le C' B^{-1/2}.
\end{equation}
\end{lemma}
\begin{proof}
Take $N$ above a fixed threshold so that the band misses $\supp\chi_0$. Then the coefficient of $Nz^2$ in $\phi_{ij}(Nz)$ has modulus $c_i N/2^j\ge c_{\min}\kappa_-$. The windows have bounded overlap, so the amplitude sum for~$d_i^0$ in~$C_z^1$ is $O(B^{-1/2}N^{-s})$. Equations \eqref{eq:vdc} and \eqref{eq:dyadic} give the bound for~$D_i^0$ uniformly in~$c_i$.

Each nonzero product at a vacant position on a high band includes a quadratic phase from \eqref{eq:prelim}, because the correction duals vanish. List its auxiliary phases by triples $(i_\ell,j_\ell,\epsilon_\ell)$, $1\le\ell\le h\le h_*$, where $i_\ell\in\mathcal I$, $j_\ell\in C_{i_\ell}$ and $\epsilon_\ell$ is the sign of the phase. On the positive half-axis, the factors $\lambda_i^0$, $\overline{\lambda_i^0}\lambda_j^0$ and $d_k^0$ carry the signs of $-i$, $i-j$ and $k$, respectively. Conjugation reverses the signs of a kernel term. On the negative half-axis all signs reverse. By Lemma~\ref{lem:group}, every occurrence of the largest~$c_i$ has the same sign. With $c_{\max}=\max_{1\le\ell\le h}c_{i_\ell}$, \eqref{eq:windows} and the choice of~$R_*$ yield
\begin{equation}\label{eq:curvature}
 \left|\sum_{\ell=1}^{h}\epsilon_\ell c_{i_\ell}N/2^{j_\ell}\right|
 \ge\big(\kappa_--(h_*-1)\kappa_+/R_*\big)c_{\max}
 =\eta_*c_{\max}.
\end{equation}
At most~$h_*$ original factors contribute quadratic coefficients. The full coefficient therefore has modulus at least $\eta_*c_{\min}-h_*C_*>0$ whenever all factors carry phases. The total coefficient of $|Nz|^\sigma$ is at most $h_*C_*$ in modulus. These bounds are uniform in $B,Q$.

Write $M_N=\|U_N\|_\infty+N^{-1}\|U_N'\|_\infty$ for a dyadic piece~$U_N$ of the inverse product. The first two lines of \eqref{eq:kernel} give the bounds
\begin{equation*}
 N^{-s}B^{-1/2}N^sN^{-s}=B^{-1/2}N^{-s},\qquad
 N^{-2s}B^{-1}N^{2s}N^{-s}=B^{-1}N^{-s}.
\end{equation*}
After extracting the phases and powers of~$Z$, these also bound the sums of the $C_z^1$ norms of the amplitudes in products without pointwise errors, since $\|b_s^{\pm1}(Nz)\|_{C_z^1}\lesssim N^{\mp s}$. The normalized derivative inserts~$\ii z$ and has the same bounds.

A type~$\mathrm{III}$ term or a correction difference replaces one factor~$N^{-s}$ by~$N^{-2}$. Absolute integration gives $M_N\lesssim B^{-1/2}N^{-1}$.

For the other products let~$m_Z$ be the sum of the powers of~$Z$ from the original factors. If $m_Z=0$, the common multipliers cancel. Using $N^{-1}\log(2+N)\lesssim N^{-s}$, the lower bound \eqref{eq:curvature} and \eqref{eq:vdc} give
\begin{equation*}
 M_N\lesssim B^{-1/2}N^{1/2-s}=B^{-1/2}N^{-\alpha}.
\end{equation*}
If $m_Z\ne0$, at most three original factors give $1\le |m_Z|\le3$. One type~$\mathrm{II}$ term supplies the sharper amplitude $N^{-1}\log(2+N)$. Apply \eqref{eq:randblock}, whose constant is uniform in the auxiliary quadratic coefficients, to obtain
\begin{equation*}
 M_N\lesssim B^{-1/2}N^{-(1-\delta)/2}\log^{3/2}(2+N)
             \lesssim B^{-1/2}N^{-\nu}.
\end{equation*}
On the fixed low band use absolute integration, since the phases have modulus one. Lemma~\ref{lem:group} bounds the number of products uniformly, and \eqref{eq:dyadic} gives \eqref{eq:small}.
\end{proof}

\subsection{Compact supports and exact inverses}\label{sec:compact}

\begin{proof}[Completion of the proof of Proposition~\ref{pr:extend}]
First fix~$B$ so that the right side of \eqref{eq:small} is less than~$\ep/4$. The group and the coefficients~$c_i$ are now fixed. The inverse transforms at $i\in\mathcal I$ may be tempered distributions. On the $j$th window, $j\ge1$, set $\xi=2^jz$ and take $Y_*>4\max_{i\in\mathcal I}c_i\sup_{z\in\supp\chi_*}|z|$. For $|y|>Y_*$,
\begin{equation*}
 \big|\partial_z[2^j(yz\pm c_i\sgn(z)z^2)]\big|
                       \ge2^{j-1}|y|.
\end{equation*}
After $A$ integrations by parts the $k$th spatial derivative of either inverse transform is bounded on this window by
\begin{equation}\label{eq:tails}
             C_{k,A}(2^j)^{1+s+k-A}(1+|y|)^{-A}.
\end{equation}
Summation gives smooth, rapidly decreasing tails with all
derivatives. The low frequency inverses are Schwartz functions.

Fix a real even cutoff~$\rho\in C_c^\infty(\R)$ equal to one near zero. For $i\in\mathcal I$ and $T>0$ set
\begin{equation*}
 d_i^T=\F\big[\rho(\cdot/T)\,\F^{-1}d_i^0\big],\qquad
 \lambda_i^T=\F\big[\rho(\cdot/T)\,\F^{-1}\lambda_i^0\big]\,.
\end{equation*}
By~\eqref{eq:tails} the omitted tails, hence $d_i^T-d_i^0$ and $\lambda_i^T-\lambda_i^0$, tend to zero in~$\Sch(\R)$ as $T\to\infty$.
Since the correction duals vanish, $\sum_{i\in\mathcal I_\G}\lambda_i^0d_i^0=1$ for each $\G\in\{\A,\B\}$. The cutoff introduces the defect
\begin{equation}\label{eq:err}
 E_\G^T=1-\sum_{i\in\mathcal I_\G}\lambda_i^T d_i^T.
\end{equation}
In the difference of the two sums, each term contains a Schwartz difference tending to zero. The uncut factors and their derivatives grow at most polynomially on the windows. Hence $E_\G^T\to0$ in~$\Sch$. In physical space,
\begin{equation*}
 \F^{-1}E_\G^T=\delta_0-\sum_{i\in\mathcal I_\G}
                 (\F^{-1}\lambda_i^T)*(\F^{-1}d_i^T).
\end{equation*}
The terms on the right are compactly supported distributions. Therefore $\F^{-1}E_\G^T\in C_c^\infty(\R)$.

Use the reserved positions to restore \eqref{eq:duals}, which is needed for the prescribed means in \eqref{eq:values}. Keep $d_{i_l}^T=\epsilon_0\wh b_l$ at these positions of~$\G$ and set
\begin{equation}\label{eq:dualrepair}
 \lambda_{i_l}^T(\xi)=\epsilon_0^{-1}
       p_l(e^{-\ii a\xi})(\ii\xi+l)^2 E_\G^T(\xi),\qquad l=0,1 .
\end{equation}
By \eqref{eq:twokernels} and \eqref{eq:bezout},
\begin{equation*}
 \sum_{l=0}^1\lambda_{i_l}^T d_{i_l}^T
 = E_\G^T\sum_{l=0}^1p_l(e^{-\ii a\xi})(1-e^{-la-\ii a\xi})^2
 = E_\G^T .
\end{equation*}
Thus the full dual sums equal one at each~$\xi$. The new duals tend to zero in~$\Sch$ and their inverse transforms are supported in a compact set, since \eqref{eq:dualrepair} differentiates and translates $\F^{-1}E_\G^T$.

Complete~$\mathbf d^T$ with $d_h^T=d_h$ on~$L_0$ and $d_r^T=0$ on~$\mathcal V$. With~$\K^T$ from~\eqref{eq:kernel}, the bounded derivatives of the original transforms ensure that each product at $r\in\mathcal V$ changes by a Schwartz function tending to zero. Thus
\begin{equation*}
 (\K^T*\mathbf d^T)_r-(\K^0*\mathbf d^0)_r\to0
     \quad\text{in }\Sch,\qquad
 \F^{-1}((\K^T*\mathbf d^T)_r)\to W_r^0
     \quad\text{in } C^{0,\alpha}.
\end{equation*}
Also $D_i^T=\F^{-1}d_i^T\to D_i^0$ in $C^{0,\alpha}$ for every~$i\in\mathcal I$. For finite~$T$ the inverse products are compactly supported by convolution and conjugate reflection. The auxiliary differences remain real and the two fixed correction differences have supremum norm below~$\ep/4$. With the group fixed, \eqref{eq:small} gives the required bounds for all sufficiently large finite~$T$. The exact duals give \eqref{eq:values} and the skew-adjoint kernel gives \eqref{eq:group}. This proves Proposition~\ref{pr:extend} and completes the proof of Theorem~\ref{th:pair}.
\end{proof}

\section{Proofs of the regularity criteria}\label{sec:criteria}

\subsection{A degree estimate for maps of vanishing mean oscillation}
\label{sec:degree}

The Fourier moduli determine the squared increment $E_u(t)=\|\Delta_tu\|_2^2$. For a continuous circle map and $0<|t|$ sufficiently small,
\begin{equation}\label{eq:basic}
 E_u(t)=2(1-\real A_u(t)),\qquad
 \left|\deg u-\frac{\imag A_u(t)}t\right|
 \le C\frac{\|\Delta_tu\|_\infty E_u(t)}{|t|} .
\end{equation}
Expand the squared chord to get the first identity. For $u(x)=e^{\ii(kx+\psi(x))}$ let $v_t=kt+\Delta_t\psi$. Its mean is~$kt$ and $\un{v_t}\le\pi$ for small~$t$. Thus
\begin{equation*}
 |v_t|\le\tfrac\pi2|\Delta_tu|,\qquad
 |kt-\imag A_u(t)|=|\av{v_t-\sin v_t}|
 \le\tfrac16\av{|v_t|^3}\lesssim\|\Delta_tu\|_\infty E_u(t).
\end{equation*}

To compare Sobolev maps, use a nonnegative $\rho\in C_c^\infty((-1,1))$ with integral one. Set $\rho_\ep(t)=\ep^{-1}\rho(t/\ep)$ and
\begin{equation*}
 u_\ep(x)=\int_\R\rho_\ep(t)u(x-t)\dd t,\qquad
 \Omega_r(u,\ep)=\sup_{|t|\le2\ep}\|\Delta_tu\|_r .
\end{equation*}
If $u\in W^{1/r,r}(\T,\Sph)$, $1<r<\infty$, then
\begin{equation}\label{eq:vmo}
             \un{1-|u_\ep|^2}=o(1),\qquad
             \Omega_r(u,\ep)=o(\ep^{1/r}).
\end{equation}
Indeed, with $I_x=(x-\ep,x+\ep)$ and $\dd\mu_\ep(t)=\rho_\ep(t)\dd t$,
\begin{align*}
 1-|u_\ep(x)|^2
 &=\tfrac12\iint|u(x-t)-u(x-t')|^2\dd\mu_\ep(t)\dd\mu_\ep(t'),\\
 \iint|u(x-t)-u(x-t')|^r\dd\mu_\ep(t)\dd\mu_\ep(t')
 &\lesssim\iint_{I_x^2}\frac{|u(y)-u(z)|^r}{|y-z|^2}\dd y\dd z=o(1)
\end{align*}
uniformly in~$x$ by absolute continuity on a periodic lift. Bounded chords and H\"older's inequality transfer the bound to the second moment. Using uniform interval kernels in the same estimate gives vanishing mean oscillation. For $|h|\le2\ep$, averaging the increment triangle inequality yields
\begin{align*}
 \|\Delta_hu\|_r^r
 &\lesssim\ep^{-1}\int_{|t|\le2\ep}
  \big(\|\Delta_tu\|_r^r+\|\Delta_{h-t}u\|_r^r\big)\dd t\\
 &\lesssim\ep\int_{|t|\le4\ep}\|\Delta_tu\|_r^r|t|^{-2}\dd t=o(\ep).
\end{align*}

The variance bound also holds for convex combinations of the smooth and normalized interval kernels. Normalizing their averages gives a homotopy through circle maps for small~$\ep$. Therefore $\deg(u_\ep/|u_\ep|)=\deg u$ by the VMO construction~\cite{BN}. For continuous maps uniform convergence gives the same identity. Define the smoothed Fourier sum
\begin{equation*}
 B_\ep(u)=\av{\imag(\overline{u_\ep}u_\ep')}
         =\sum_{n\in\Z}n|\wh\rho(\ep n)|^2|\wh u(n)|^2 ,
\end{equation*}
where $\wh\rho$ is the transform on~$\R$. The degree of the normalized map is $\av{\imag(\overline{u_\ep}u_\ep')/|u_\ep|^2}$. Since $|u_\ep|\le1$ and $|u_\ep|$ is bounded away from zero,
\begin{equation}\label{eq:comm}
 |\deg u-B_\ep(u)|\le C\av{(1-|u_\ep|^2)|u_\ep'|}.
\end{equation}
The variance identity and cancellation of the derivative kernel, $u_\ep'=\int\rho_\ep'(t)(u(\cdot-t)-u)\dd t$, give
\begin{equation}\label{eq:sm}
 \begin{aligned}
 \|1-|u_\ep|^2\|_{r/2}&\lesssim \Omega_r(u,\ep)^2&& (2\le r\le\infty),\\
 \|u_\ep'\|_r&\lesssim \ep^{-1}\Omega_r(u,\ep)&& (1\le r\le\infty).
 \end{aligned}
\end{equation}
Equality of the Fourier moduli gives the common quantities
\begin{equation*}
 A_f=A_g,\quad E_f=E_g,\quad
 B_\ep(f)=B_\ep(g),\quad\Omega_2(f,\ep)=\Omega_2(g,\ep).
\end{equation*}

\subsection{The two scales and their endpoints}\label{sec:endpoints}

\begin{proof}[Proof of Theorem~\ref{th:criteria}]
For (i), use $A_f=A_g$ and $E_f=E_g\lesssim|t|^{2\alpha}$ in \eqref{eq:basic}. The better exponent~$\alpha$ controls the common squared increment. The two sup norms of the increments give
\begin{equation*}
 |\deg f-\deg g|
 \lesssim (|t|^\alpha+|t|^\beta)E_f(t)/|t|
 \lesssim |t|^{3\alpha-1}+|t|^{2\alpha+\beta-1}.
\end{equation*}
If $2\alpha+\beta>1$, both powers are positive because $3\alpha\ge2\alpha+\beta$. If $2\alpha+\beta\le1$, take
\begin{equation*}
 \alpha_*=\max\{\alpha,1/3\}<1/2,\qquad
 \beta_*=1-2\alpha_*\ge\beta .
\end{equation*}
Theorem~\ref{th:pair} gives a counterexample in $C^{0,\alpha_*}\times C^{0,\beta_*}\subset C^{0,\alpha}\times C^{0,\beta}$. If $\alpha_*>1/3$, it has $\lim_{t\to0}\imag A_g(t)/t=\deg f=1$ by \eqref{eq:basic}, while $\deg g=0$.

At equality $2\alpha+\beta=1$ with unequal degrees, the first inequality above also forces $E_f(t)\gtrsim|t|^{2\alpha}$. Consequently
\begin{equation*}
 E_f(t)=E_g(t)\asymp |t|^{2\alpha},\qquad
 [f]_{\alpha,1/\alpha}^{1/\alpha}
 \ge\int_0^{t_0}\frac{\|\Delta_tf\|_2^{1/\alpha}}{t^2}\dd t
 \gtrsim\int_0^{t_0}\frac{\dd t}t=\infty ,
\end{equation*}
using $1/\alpha>2$. This is why the Sobolev counterexample below uses a strict inequality in the embedding.

For (ii), bounded chords give
\begin{equation*}
 [u]_{1/r,r}^r\le2^{r-p}[u]_{1/p,p}^p,\qquad p\le r<\infty .
\end{equation*}
If $p\le2$ then $f\in H^{1/2}$, and $E_g=E_f$ gives $g\in H^{1/2}$. For $u=f,g$, use \eqref{eq:comm} with the $L^1$ bound on the defect in \eqref{eq:sm} and $\|u_\ep'\|_\infty\lesssim\ep^{-1}$ to obtain
\begin{equation*}
 |\deg u-B_\ep(u)|\lesssim
 \ep^{-1}\Omega_2(u,\ep)^2=o(1)
\end{equation*}
by \eqref{eq:vmo}. If $q\le3$ then both maps lie in $W^{1/3,3}$ and \eqref{eq:comm} gives
\begin{equation*}
 |\deg u-B_\ep(u)|\lesssim
 \|1-|u_\ep|^2\|_{3/2}\|u_\ep'\|_3
 \lesssim\ep^{-1}\Omega_3(u,\ep)^3=o(1).
\end{equation*}
In both ranges the limit of the common $B_\ep$ is the degree of each map.

For $2<p\le q$ and $q>3$ choose
\begin{equation}\label{eq:uchoice}
            \max(1/p,1/3)<u<1/2,\qquad b=1-2u .
\end{equation}
Theorem~\ref{th:pair} gives \eqref{eq:pair} with $f\in C^{0,u}$ and $g\in C^{0,b}\cap W^{1/q,q}$. The integral $\int_0^1t^{pu-2}\dd t$ is finite by $pu>1$, giving $f\in W^{1/p,p}$.
\end{proof}

\begin{proof}[Proof of Corollary~\ref{th:cross}]
If $q\le2$, the map $g$ and hence $f$ by $E_f=E_g$ belong to~$H^{1/2}$. The preceding degree argument applies. For $2<q\le3$, we have $g\in W^{1/3,3}$ and $B_\ep(g)\to\deg g$. Equality of the Fourier moduli transfers the $L^2$ increment bound from~$g$ to~$f$. In \eqref{eq:comm} this gives
\begin{align*}
 \Omega_2(f,\ep)&=\Omega_2(g,\ep)\le\Omega_q(g,\ep)=o(\ep^{1/q}),\\
 |\deg f-B_\ep(f)|&\lesssim
 \Omega_2(f,\ep)^2\ep^{-1}\Omega_\infty(f,\ep)
                       =o(\ep^{2/q+a-1}).
\end{align*}
This proves equality for $a\ge1-2/q$, including the endpoint.

If $q>3$ and $a\ge1/2$, then $\Omega_2(u,\ep)=O(\ep^{1/2})$ for both maps. Their defects satisfy $\un{1-|u_\ep|^2}=o(1)$ by continuity or \eqref{eq:vmo}. Interpolating this bound with the $L^1$ estimate in \eqref{eq:sm} gives
\begin{align*}
 \|1-|u_\ep|^2\|_2
 &\le \un{1-|u_\ep|^2}^{1/2}\|1-|u_\ep|^2\|_1^{1/2}=o(\ep^{1/2}),\\
 \|u_\ep'\|_2&=O(\ep^{-1/2}),\qquad |\deg u-B_\ep(u)|=o(1).
\end{align*}
The limit of the common $B_\ep$ again gives equality of degrees.

For counterexamples take the pair $(F,G)$ of Theorem~\ref{th:pair} at $(u,1-2u)$. If $2<q\le3$ and $a<1-2/q$, take
\begin{equation*}
 1/q<u<(1-a)/2,\qquad (f,g)=(G,F)\in C^{0,a}\times W^{1/q,q}.
\end{equation*}
The containments follow from $qu>1$ and $1-2u>a$. For $q>3$ and $a<1/2$, take
\begin{equation*}
 \max\{a,1/3\}<u<1/2,\qquad (f,g)=(F,G)\in C^{0,a}\times W^{1/q,q}.
\end{equation*}
In both cases the Fourier moduli agree and the degrees differ.
\end{proof}

\section*{Acknowledgements}
\noindent\hspace*{2\fontdimen2\font}Wenming Zou is supported by National Key R\&D Program of China
(Grant 2023YFA1010001) and National Natural Science Foundation of
China (No.~12571123 and No.~12671139).

\section*{Data Availability}
\noindent\hspace*{2\fontdimen2\font}No data was used for the research described in this paper.

\section*{Statements and Declarations}
\noindent\textbf{Conflict of interest.} On behalf of all authors, the
corresponding author states that there is no conflict of interest.

\medskip
\noindent\textbf{Generative AI disclosure.}
OpenAI's ChatGPT was used to assist in discussing some ideas and technical details, identifying references, checking estimates
and preparing the manuscript. The authors proposed the core mathematical ideas and approaches, and independently wrote the manuscript.Responsibility for the
mathematical results, references and final text rests with the authors.

\end{document}